%% file: nn_article.tex
\documentclass[hidelinks,onefignum,onetabnum]{siamart251216}

\input{ex_shared}

\ifpdf
\hypersetup{
  pdftitle={Neural Subdomain Solvers for Overlapping Schwarz Methods: A Study of Generalization and Convergence},
  pdfauthor={Yujie Gong, Axel Klawonn, Martin Lanser, and Janine Weber-Hamacher}
}
\fi

\usepackage{ifthen}%
\newcommand{\mycomment}[1]{%
\ifthenelse{\isodd{\value{page}}}{%
\normalmarginpar%
\marginpar{\tiny {#1}}%
}{%
\reversemarginpar%
\marginpar{\tiny {#1}}%
}}%

\begin{document}

\maketitle

\renewcommand{\thefootnote}{\fnsymbol{footnote}}

\footnotetext[2]{Department of Mathematics and Computer Science, University of Cologne, Weyertal 86-90, 50931 K\"oln, Germany, \email{yujie.gong@uni-koeln.de, axel.klawonn@uni-koeln.de, martin.lanser@uni-koeln.de, janine.weber@uni-koeln.de}, url: \url{http://www.numerik.uni-koeln.de}} 
\footnotetext[3]{Center for Data and Simulation Science, University of Cologne, Germany, url: \url{http://www.cds.uni-koeln.de}}

\begin{abstract}
Domain decomposition methods are widely used for the efficient solution of large-scale systems of partial differential equations with additive Schwarz methods being among the established approaches for constructing scalable preconditioners. In this work, neural surrogate models are investigated as replacements for local subdomain solvers in one- and two-level additive Schwarz preconditioners. Instead of explicitly applying the local inverse operators, their action on the local residual is approximated using neural networks. Three architectures are considered: U-Net, Fourier Neural Operator (FNO), and Deep Operator Network (DeepONet). A central focus is placed on the generalization capabilities of locally trained surrogate models. Training is restricted to a single, fixed subdomain size and a limited set of right-hand sides. Generalization is assessed across substantially different settings, including varying subdomain sizes, alternative METIS-based domain decompositions, and different finite element discretizations. The surrogate models are incorporated into flexible Krylov methods to account for the nonlinear and potentially variable nature of the resulting preconditioners. Consequently, the accuracy of the global solution continues to be controlled by the convergence of the outer iterative solver, independently of the local approximation errors. Numerical experiments demonstrate that all three architectures can successfully replace the local solvers, with only moderate increases in iteration counts, particularly for two-level methods. The best overall performance is obtained with U-Net. For all surrogates, an additional Jacobi-based correction is found to improve the approximation quality. Overall, the results demonstrate the potential of locally trained neural surrogates as transferable components of scalable domain decomposition preconditioners.
\end{abstract}



\section{Introduction}
Large-scale scientific computing is essential for high-fidelity simulations of practical engineering and scientific problems. 
As the size and complexity of these problems continue to increase, the computational cost required to obtain accurate solutions grows significantly, often becoming the primary bottleneck. Domain decomposition preconditioners have proven to be effective techniques for addressing this challenge through a divide-and-conquer strategy; see, for example, the following monographies for more details \cite{dolean_introduction_2015,barry_dd_2004,toselli_domain_2005}. These methods partition the global problem into multiple smaller subdomain problems whose efficient and parallel solution is critical to the overall performance of the preconditioner. Traditionally, subdomain solves rely on direct or incomplete factorizations, such as LU and ILU factorizations. However, for large-scale problems, these approaches can lead to substantial setup costs, and their inherently sequential nature as well as their sparse structure limit the achievable performance on modern massive parallel hardware such as GPUs. While factorization-based subdomain solvers are generally robust, they must be reconstructed whenever the underlying discretization changes. As a result, the factorization cannot be reused directly as an exact solver across different discretizations, even when the resulting linear systems exhibit similar algebraic structure. 

Recent advances in deep learning have stimulated significant interest in developing data-driven methods for different components within classical methods of scientific computing. Among these approaches, neural operators~\cite{li_fourier_2020,lu_deeponet_2019} have emerged as a particularly promising framework for solving partial differential equations (PDEs). 
Unlike conventional neural networks that learn mappings between finite dimensional vectors, neural operators are designed to learn mappings between function spaces, thereby approximating the solution operator of a PDE. As a consequence, neural operators can be independent of the underlying discretization and are capable of being evaluated on meshes different from those used during training. These properties make neural operators attractive for large-scale scientific computing and have motivated extensive research in recent years \cite{boulle_data-driven_2022,boulle_mathematical_2024,li_fourier_2020,li_neural_2020,lu_deeponet_2019}.

Most existing neural-operator-based approaches focus on directly approximating the solution of a PDE. Although these methods have demonstrated impressive performance for many benchmark problems, the accuracy of the prediction ultimately depends on the quality and representativeness of the training data. Consequently, the obtained solution may not satisfy the accuracy and robustness requirements of high-fidelity scientific simulations, where strict error control is often required. Furthermore, many neural PDE solvers are designed as standalone solvers rather than components that can be integrated into established numerical algorithms. A promising alternative is to embed neural networks within classical numerical frameworks, for example, as linear or nonlinear preconditioner within an iterative solution method. In such approaches, the accuracy and convergence of the computation remain governed by the underlying numerical solver, while the neural network serves as an accelerator for the computationally most expensive components. This strategy combines the reliability of traditional numerical methods with the efficiency and expressiveness of modern machine learning models in the sense of scientific machine learning (SciML)~\cite{USDpt:SciML}.
A recent overview of machine learning-enhanced iterative methods for systems of linear and nonlinear equations is provided in~\cite{meng2026overview}.

To address these limitations, in this paper, we propose a novel accelerator-friendly subdomain solver based on modern neural operator architectures. Unlike neural PDE solvers that directly approximate the solution and therefore introduce an inherent approximation error, the proposed networks are exclusively employed as a component of a preconditioner. Consequently, the overall accuracy and convergence of the simulation remain controlled by the underlying iterative solver while benefiting from the efficiency of the learned model. In addition, the proposed approach naturally maps onto modern accelerator hardware through highly parallel tensor operations, providing significantly greater parallelism than traditional factorization-based local solvers.

A further key advantage of the proposed method is its strong ability to generalize across problem configurations. Conventional subdomain solvers depend explicitly on the local system matrix and therefore require a new factorization where ever the mesh resolution, subdomain size, or partitioning changes. In contrast, the neural-operator-based solver can be reused without retraining on problems with different mesh sizes, overlap widths, and subdomain geometries, including irregular partitions generated by METIS \cite{karypis_multilevelk-way_1998}. Furthermore, the method remains effective across linear systems arising from different discretization choices, such as different finite element spaces and boundary conditions. This transferability substantially reduces preprocessing costs and improves the practicality of domain decomposition methods for large-scale scientific computing.

Numerous neural operator architectures have been proposed in recent years. Among the most widely studied approaches are the Fourier Neural Operator (FNO) and its variants \cite{duruisseaux_fourier_2026,kossaifi_multi-grid_2023,kovachki_universal_2021,li_fourier_2023,li_fourier_2020,you_mscalefno_2026}, which perform operator learning through spectral convolution layers and have demonstrated strong performance across a broad range of PDE problems. Another influential family of neural operators is the Deep Operator Network (DeepONet) and its extensions \cite{lu_deeponet_2019,lu_learning_2021,lu_comprehensive_2022,lu_multifidelity_2022,wang_learning_2021}, which employ branch and trunk network structures to learn nonlinear operators and are supported by theoretical approximation results. A detailed comparison between FNO and DeepONet can be found in \cite{lu_comprehensive_2022}.  
In addition, general principles for constructing neural operators from existing neural-network architectures have been investigated in \cite{berner_principled_2025}.

Besides dedicated neural-operator architectures, convolutional neural networks (CNNs) have also demonstrated considerable potential as surrogate models for scientific computing. 
For example, \cite{bhatnagar_prediction_2019} employed CNNs to predict flow fields in computational fluid dynamics, while \cite{azulay_multigrid-augmented_2023} combined U-Net and multigrid techniques for the solution of Helmholtz equations. More recently, \cite{dimola_neural_2025,dimola_numerical_2026} investigated the use of U-Net as a learned preconditioner for mixed dimensional PDE systems.  
In~\cite{eichinger_surrogate_2022,grimm_learning_2025,klaes_flow-rate-conserving_2026}, U-Nets or CNNs are used as local surrogate models for the prediction of flow fields in varying artery geometries. 
These developments suggest that both neural-operator architectures and CNN-base models provide promising candidates for learning local solution operators. Therefore, in this work we consider FNO, DeepONet, and U-Net as representative architectures for the construction of neural-network-based subdomain solvers.

Beyond learning solution operators for continuous PDE problems, learning-based methods have also been investigated for accelerating the solution of discretized linear systems. In particular, graph neural networks (GNNs) have been employed to learn algebraic information from sparse matrices and construct data-driven approximations of inverse operators or preconditioners. Recent studies have used GNNs to approximate incomplete factorization procedures and integrate the resulting models within Krylov subspace methods to accelerate iterative solvers~\cite{chen_graph_2024,hausner_neural_2024,li_learning_2023,trifonov_learning_nodate,yusuf_constructing_2024}. These approaches have demonstrated the potential of machine learning techniques for large-scale linear algebra; however, their primary focus remains on learning matrix factorizations or algebraic preconditioners associated with a particular discretized operator. 

Combining machine learning techniques with domain decomposition methods has by now been established as a promising direction for large-scale scientific computing. A comprehensive overview of the interaction between machine learning and domain decomposition methods is provided in \cite{klawonn_machine_2024}. Existing research has primarily focused on enhancing the coarse-level correction within domain decomposition frameworks.  An early contribution in this direction uses neural networks to identify critical edges for adaptive coarse-space enrichments in FETI-DP methods~\cite{Heinlein2019MLAdaptiveDD}. Subsequent work directly predicts the adaptive coarse constraints~\cite{Klawonn2024LearningFETIDP}. This approach has since been extended to ML-based coarse spaces for overlapping Schwarz methods~\cite{Klawonn2026TransferableCoarseSpaces}. Alternative approaches are often based on neural operators. For example, \cite{kopanicakova_deeponet_2025,oh_deeponet_2026} employ DeepONet as a second-level preconditioner, while \cite{levrero-florencio_nspod_2026} proposes a DeepONet-based coarse solver whose performance is comparable to algebraic multigrid methods. The design of neural operator architectures for coarse space correction has also been investigated in \cite{melchers_when_2026}. More recently, \cite{mao_accurate_2026} explored the use of FNO with additive Schwarz methods, where FNOs are employed both as local subdomain solver and as components of the coarse correction. Their framework incorporates problem specific auxiliary features processed by a CNN module and couples the network training process with FGMRES~\cite{saad_flexible_1993} 
and fixed point iterations, allowing the network predictions to influence the subsequent Krylov subspace construction.

Despite these encouraging developments, the use of neural operators as practical replacements for the local subdomain solvers remains relatively unexplored. In many domain decomposition methods, the computational bottleneck originates from the repeated solution of local problems, which are typically handled through sparse factorizations such as LU decomposition. This work therefore focuses on learning the action of the local solver directly. In contrast to existing approaches that rely on sophisticated training procedures or tightly coupled solver-network interactions, we demonstrate that relatively simple neural operator architectures and a straightforward training pipeline are sufficient to construct accurate and transferable subdomain solvers.

The remainder of this paper is organized as follows. Section 2 introduces the model problem and reviews the one-level and two-level additive Schwarz preconditioners. Section 3 presents the neural network architectures considered in this work. Section 4 reports the training procedure and numerical experiments, including the performance of the learned models as subdomain solvers for a wide range of unseen test cases. Finally, Section 5 concludes the paper.

\section{Domain decomposition methods and surrogate models for subdomain solvers}

To motivate the proposed approach, it is useful to first consider domain decomposition methods from the perspective of solution operators. In this paper, we consider Poisson's equation as a proof of concept, but illustrate the idea for the more general partial differential equation 
\begin{equation}
	\mathcal{L}(u) = f,
\end{equation} 
where $\mathcal{L}$ denotes the differential operator defining the problem and may include differential terms, coefficient functions, boundary conditions, and other problem-specific parameters. Together with the source term $f$, these quantities completely characterize the PDE.
For many classes of PDEs, the relationship between the problem definition and its corresponding solution can be viewed as an operator mapping. Let $\Omega$ be the computational domain which is partitioned into a set of overlapping or nonoverlapping subdomains $\Omega_i$ such that $\bar{\Omega} = \cup_{i=1}^{n_p}\bar{\Omega}_i$. Restricting the PDE to a particular subdomain $\Omega_i$ , the local solution process can be represented by a local solution operator
\begin{equation}
	\mathcal{G}_i: a(x)|_{\Omega_i}\mapsto u(x)|_{\Omega_i},
\end{equation}
where $x\in \Omega_i\subset\mathbb{R}^n$ denotes the spatial coordinate, $a(x)\in \mathcal{V}_1$ represents the collection of functions that define the local problem, and $u(x)\in \mathcal{V}_2$ denotes the corresponding solution. 
Depending on the application, $a(x)$ may include coefficients, source terms, initial conditions, boundary data, or other problem-dependent quantities. The operator $\mathcal{G}_i$ therefore encapsulates the mapping from the local problem description to its solution. Throughout this work, we use Poisson's equation as a model problem to illustrate the proposed framework.

Domain decomposition methods are divide-and-conquer strategies which decompose a given problem into a number of smaller subproblems, that is, subdomains. This strategy often leads to easier parallelizable algorithms where the subproblems can be solved on different processors. Often, an additional problem is needed for parallel scalability, the so-called global/coarse problem or second level, which is also useful to gather and connect local information obtained from the solution of the local subproblems. The coarse problem is also necessary to obtain a domain decomposition method that converges robustly with respect to certain parameters, for example, discontinuous coefficients in stationary diffusion problems.
From this viewpoint, a domain decomposition algorithm consists of two fundamental components: the application of local solution operators on individual subdomains and the exchange of information between neighboring subdomains. By replacing a large global problem with a collection of smaller local problems, the method significantly reduces the computational complexity associated with the geometry and the size of the original domain. In practice, however, PDEs are solved numerically. After discretization, the continuous operator $\mathcal{G}_i$ is replaced by its discrete counterpart
\begin{equation}
	\mathcal{G}_i^h : a^h|_{\Omega_i^h} \mapsto u^h|_{\Omega_i^h},
\end{equation}
where $a^h$ and $u^h$ are the vectors defined on the discrete subdomain $\Omega_i^h$.  Unlike the continuous operator $\mathcal{G}_i$, the discrete operator $\mathcal{G}_i^h$ depends explicitly on the mesh and discretization scheme. Consequently, changing the mesh resolution leads to a different algebraic problem and requires the construction of a new local solver. Furthermore, domain decomposition algorithms repeatedly apply the same local operator throughout the iterative solution process, making local solves one of the dominant computational building blocks and costs.

This observation motivates the use of surrogate models to approximate the action of the local solution operator 
\begin{equation}
	\mathcal{G}_i^{\text{surrogate}}\approx\mathcal{G}_i.
\end{equation}
Modern machine learning based surrogate models are particularly attractive in this context because they aim to learn a mapping between function spaces and therefore retain some of the operator perspective that is lost after discretization. As a result, they offer the possibility of constructing reusable local solvers that generalize across different meshes and problem configurations.

Since standalone domain decomposition methods may converge slowly for challenging problems, they are most commonly employed today as preconditioners within Krylov subspace methods. The additive Schwarz method (ASM)~\cite{toselli_domain_2005}
is a widely used domain decomposition preconditioner for Krylov subspace methods due to its effectiveness and parallel scalability. Given a linear system from the discretization and possibly linearization of a partial differential equation
\begin{equation}
	A u  = b,
\end{equation}
the application of the ASM preconditioner requires solving a collection of local subdomain problems. Let the computational domain $\Omega$ be discretized by a mesh $\Omega_h$ and partitioned into $n_p$ overlapping subdomains $\Omega_i,\; i=1,...,n_p$. For each subdomain, the local matrix is defined as
\begin{equation}
	A_i = R_i A R_i^T,
\end{equation}
where $R_i$ is the restriction operator associated with subdomain $\Omega_i$ and $A_i$ is the local matrix corresponding to the discretized subdomain problem. The additive Schwarz preconditioner is given by 
\begin{equation}
	M_{ASM}^{-1} = \sum_{i=1}^{n_p} R_i^T A_i^{-1} R_i.
	\label{eq:ASM}
\end{equation}
From the operator perspective introduced previously, the local inverse operator $A_i^{-1}$ can be regarded as an approximation of the discrete solution operator $\mathcal{G}_i^h$. Both operators map the discrete representation of a local problem to its corresponding discrete solution on the subdomain.
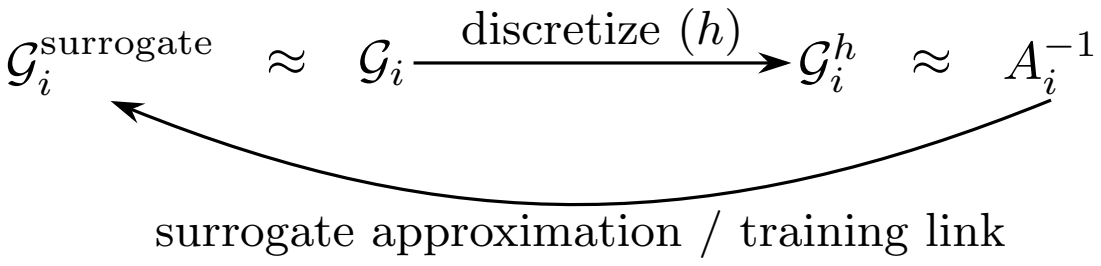
\begin{figure}
	\centering
	\begin{tikzpicture}[
		every node/.style={font=\normalsize, inner sep=1pt},
		arr/.style={-{Stealth[length=2.2mm, width=1.4mm]}, semithick}
		]
		\node (surr) {$\mathcal{G}_i^{\text{surrogate}}$};
		\node (approx1) [right=0.25cm of surr] {$\approx$};
		\node (cont) [right=0.25cm of approx1] {$\mathcal{G}_i$};
		\node (disc) [right=2.5cm of cont] {$\mathcal{G}_i^h$};
		\node (approx2) [right=0.25cm of disc] {$\approx$};
		\node (inv)  [right=0.25cm of approx2] {$A_i^{-1}$};
		
		\draw[arr] (cont) -- node[above, font=\small] {$\text{discretize } (h)$} (disc);
		
		\draw[arr] (inv.south) to[bend left=22]
		node[below, font=\small] {$\text{surrogate approximation / training link}$}
		(surr.south);
	\end{tikzpicture}
	\caption{The relationship between the local solution operator, discretized local solution operator and local surrogate model.}
	\label{fig:operator_relation}
	\vspace{-1.7em}
\end{figure}
This observation provides the key motivation for the proposed approach. The dominant cost of applying the ASM preconditioner is the action of the local inverse operators $A_i^{-1}$, which in practice requires solving local linear systems on each subdomain. In a typical implementation, sparse direct solvers are used to factorize $A_i$ in the setup of the preconditioner and to perform forward backward solves in its application. This is computationally expensive and unsuitable for modern hardware architectures, which are primarily based on accelerators. Especially for large subdomains, these local solves can account for a significant fraction of the overall computational cost.
To reduce the cost, we investigate replacing the action of $A_i^{-1}$ with a neural network approximation. A key observation is that the required training data could be naturally generated during the Krylov iteration. Specifically, each application of the ASM preconditioner produces input-output pairs of the form 
\begin{eqnarray}
	(r_i, A_i^{-1}r_i),
\end{eqnarray}
where $r_i = R_i r$ denotes the local vector obtained  by restricting a global vector, for example, the residual $r$, to the subdomain $\Omega_i$. The number of available samples grows with both the number of Krylov iterations and the number of subdomains, enabling the construction of large training datasets from a single simulation. 
\begin{remark}
The local correction problem in additive Schwarz preconditioning can equivalently be reformulated as a local solution problem, whose right-hand side consists of the original source term restricted to the subdomain and contributions from the current solution outside the subdomain. Although this formulation could also be used to train a surrogate model, the source term remains fixed for a given global problem, with variations arising only from the exterior contributions. In contrast, the restricted global residual varies throughout the subdomain during Krylov iterations, providing more diverse inputs for the neural-network surrogate.
\end{remark}

To further improve the robustness and scalability of the proposed approach, we also consider the use of a mechanism for global exchange of information. To obtain this, we define the coarse preconditioner by 
\begin{equation}
	M_{coarse}^{-1} = R_0^T A_0^{-1} R_0,
\end{equation}
where $A_0$ denotes the coarse-level operator, $R_0$ is the restriction operator from the fine space to the coarse space, and $R_0^T$ is the corresponding extension operator. The coarse correction is designed to capture the global components of the error that are not efficiently reduced by local subdomain solves. Combining the coarse preconditioner with the one-level additive Schwarz method yields the classical two-level additive Schwarz preconditioner, which forms the basis of the two level-framework considered in the numerical experiments. In this paper, we combine the preconditioners additively. Since the proposed surrogate models are used only to approximate the local subdomain solves, the coarse correction remains unchanged and continues to provide global information across the computational domain.

The advantages of our approach are
\begin{itemize}
	\item The learned surrogate models are employed exclusively within the preconditioner, leaving the underlying discretization and iterative solver unchanged. Consequently, the solution accuracy remains controlled by the classical numerical solver.
	\item Combined with a Jacobi pre-smoother, the ML-based subdomain solvers provide effective approximations of exact local solves while offering an accelerator friendly alternative to factorization-based methods.
	\item The trained surrogate models generalize to unseen problem configurations through working for the subdomain problem, including different mesh resolutions, finite-element discretizations, and boundary conditions, without requiring retraining.
	\item The proposed approach accommodates subdomains of different sizes and spatial locations. Furthermore, a simple embedding procedure enables the trained networks to handle irregular subdomain geometries.
	\item By learning local solution operators rather than the global solution operator, the proposed approach avoids the need for large network operating on entire computational domain.
	\item An efficient training-data generation procedure is developed using Krylov subspace iterations, allowing a large number of training samples to be collected from relatively few PDE solves without relying on a particular Krylov method.
\end{itemize}

\section{Neural network architectures for surrogate models}
In this section, we introduce three neural network architectures used to approximate the local solution operators arising in the ASM: the U-Net, the Fourier neural operator (FNO), and the deep operator network (DeepONet). These architectures represent three distinct approaches for surrogate solvers. U-Net is a convolutional architecture that learns a mapping between discretized input and output fields through a multilevel encoder-decoder structure. In contrast, FNO and DeepONet are operator-learning architectures designed to approximate mappings between function spaces. Owing to these different design principles, the three networks exhibit different levels of discretization dependence and flexibility with respect to subdomain size and resolution. In the proposed framework, each architecture is trained to replace the exact local solve within ASM, allowing us to investigate how the choice of network architecture affects both prediction accuracy and the convergence behavior of the resulting preconditioned Krylov method.

\subsection{U-Net}
\label{subsec:unet}
U-Net is a convolutional neural network architecture originally developed for medical image segmentation \cite{ronneberger_u-net_2015} and now widely used in scientific machine learning. The architecture consists of an encoder path, a decoder path, and skip connections linking corresponding resolution levels. Owing to its multiscale structure, U-Net is well suited for learning mappings between discretized fields defined on structured grids. In the present work, U-Net is used as a surrogate local solver by approximating the mapping from a discretized local right-hand side to the corresponding local solution.

\begin{figure}[h]
	\includegraphics[width=\linewidth]{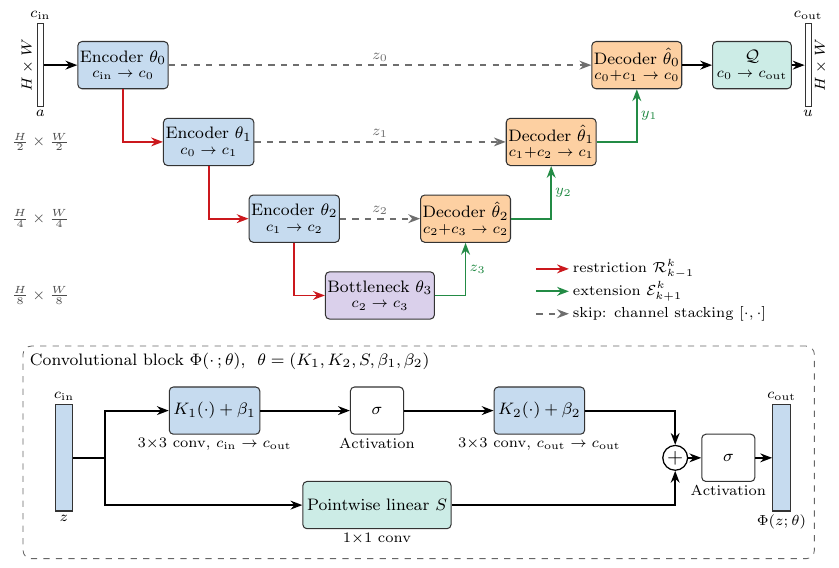}
	\vspace{-1.7em}
	\caption{The architecture of U-Net. The blue blocks on the top panel show the encoder path and the orange blocks show the decoder path. The $H, W$ terms on the left show the spatial resolution at each layer. The variables $c_i$, $i=0,1,2,3$ in each block denote the changing of the number of channels for each block and $c_{in}$ and $c_{out}$ shows the input and output channel size. The bottom panel shows the architecture for one convolutional block.}
	\label{fig:unet_arch}
	\vspace{-1.7em}
\end{figure}
An illustration of the architecture is shown in Fig. \ref{fig:unet_arch}. The basic building block is a residual convolution block, which we denote abstractly by 
\begin{equation}
	\Phi(z;\theta),
\end{equation}
where $\theta$ represents the trainable parameters. The encoder constructs a hierarchy of feature representation through alternating convolution blocks and pooling operations. Let $\mathcal{R}_{k-1}^k$ denote the pooling operator from level $k-1$ to level $k$. The encoder states are defined by 
\begin{equation}
	z_0 = \Phi(a;\theta_0),\qquad z_k = \Phi(\mathcal{R}_{k-1}^k(z_{k-1});\theta_k), \ k=1,\ldots,L,
\end{equation}
where $a$ denotes the input field.

The decoder restores spatial resolution through an extension operator $\mathcal{E}_{k+1}^k$ and combines coarse-scale information with encoder features through skip connections. Its states satisfy
\begin{equation}
	y_L = z_L,
\end{equation}
and 
\begin{equation}
	 y_k = \Phi([z_k,\mathcal{E}_{k+1}^k(y_{k+1})];\hat{\theta}_k), \ k = 0, \ldots, L-1,
\end{equation}
where $[\cdot, \cdot]$ denotes concatenation in the channel dimension. A final projection layer maps the feature representation to the predicted solution,
\begin{equation}
	u = \mathcal{Q} (y_0; \theta_q).
\end{equation}

For the problem considered in this work, the input vector is reshaped into a two-dimensional array before being processed by the network. U-Net contains three encoder levels, three decoder levels, and a bottleneck block. Max pooling is used for the restriction operator $\mathcal{R}_{k-1}^k$, while bilinear interpolation is used for the extension operator $\mathcal{E}_{k+1}^k$. The input consists of a single channel ($c_{in} = 1$) with an initial feature width $c_0 = 64$. The number of channels doubles after each encoder level,
\begin{equation}
	c_{i+1} = 2 c_i \qquad i=0,1,2.
\end{equation}
All convolutional layers use $3\times3$ kernels with zero padding and ReLU activation functions.

\subsection{Fourier neural operator}
\label{subsec:fno}
\begin{figure}[h]
	\vspace{-1em}
	\includegraphics[width=\linewidth]{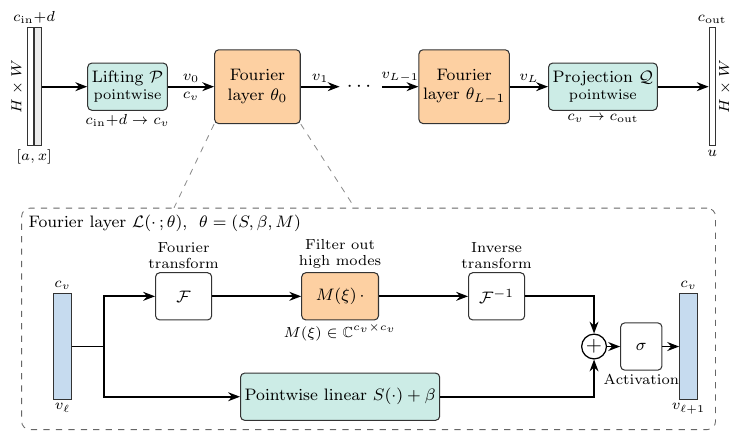}
	\vspace{-1.7em}
	\caption{The architecture of FNO. $H\times W$ indicates the input size. The variable $c_{in}$ is the number of channels that defines the problem. $d$ channels of coordinate are concatenated to it as the input to the network. The variable $c_{out}$ shows the  channel size of the output layer. $c_v$ shows the number of the channels in each Fourier layers. The architecture of one Fourier layer is shown in the bottom panel.}
	\label{fig:fno_arch}
	\vspace{-1.2em}
\end{figure}

The Fourier neural operator (FNO) \cite{li_fourier_2020} is an operator-learning architecture designed to approximate mappings between function spaces. In the context of PDEs, FNO aims to learn the solution operator that maps forcing terms, coefficients, or boundary data to the corresponding solutions. Unlike conventional convolutional neural networks, FNO performs global convolutions in Fourier space, allowing long-range interactions to be captured efficiently. An illustration of the architecture is shown in Fig. \ref{fig:fno_arch}.

The input  field $a$, together with the spatial coordinates $x$, is first lifted to a higher-dimensional latent representation,
\begin{equation}
	v_0 = \mathcal{P}(a,x;\theta_p),
\end{equation}
where $\mathcal{P}$ denotes the lifting operator. The latent representation is then processed by a sequence of Fourier layers. In each layer, the feature representation is transformed to Fourier space, a learnable linear transformation is applied to a selected set of Fourier modes, and the result is mapped back to physical space through an inverse Fourier transform. A local linear transformation is added through a residual connection before applying a nonlinear activation function.

A Fourier layer can be written as 
\begin{equation}
	\mathcal{L}(v;\theta) = \sigma (\mathcal{K}_M v + Sv +\beta),
\end{equation}
where $\theta (S,M,\beta)$ denotes the trainable parameters and $\mathcal{K}_M$ represents the spectral convolution operator. The spectral convolution is defined by
\begin{equation}
	\hat{v} = \mathcal{F}v,
\end{equation}
\begin{equation}
	\hat{w}(\xi, \hat{v}) = \begin{cases} M(\xi) \hat{v}(\xi),\ &\xi \in \Xi_m, \\0,&\text{otherwise},\end{cases}
\end{equation} 
\begin{equation}
	\mathcal{K}_M v = \mathcal{F}^{-1} \hat{w}.
\end{equation}
where $\Xi_m$ denotes the set of retained Fourier modes and $M(\xi)$ contains the learnable spectral weights. The latent states satisfy
\begin{equation}
	v_{l+1} = \mathcal{L}(v_l; \theta_l), \qquad l = 0 ,\ldots,L - 1.
\end{equation}

After the Fourier layers, a projection operator maps the latent representation to the output space,
\begin{equation}
	u = \mathcal{Q}(v_L; \theta_q).
\end{equation}

Within the present framework, FNO serves as a surrogate local solver by approximating the mapping from a discretized local right-hand side to the corresponding local solution. Compared with U-Net, the use of global spectral convolutions provides an alternative mechanism for capturing dependencies across the entire subdomain.

For all experiments, we use $L=4$ Fourier layers with latent width $c_v=12$. The input and output feature dimensions are both one ($c_{in}=c_{out}=1$). In each spatial direction, the lowest 15 Fourier modes are retained in the spectral convolution, and GELU is used as the activation function.

\subsection{Deep operator network}
\label{subsec:don}
\begin{figure}[h]
	\vspace{-1.3em}
	\centering
	\includegraphics[width=0.8\linewidth]{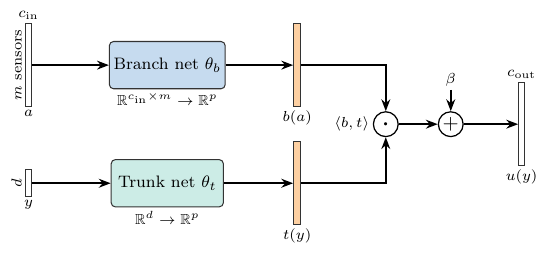}
	\vspace{-1.7em}
	\caption{The architecture of DeepONet which contains the branch and trunk network. $c_{in}$ denotes the number of input channels to the branch network, each of size $m$. The input size to the trunk network is the coordinate in dimension $d$. They generate the output of the same dimension $p$ which is followed by an inner product to obtain the prediction.  $c_{out}$ denotes the number of output channels from DeepONet.}
	\label{fig:deeponet_arch}
	\vspace{-1.7em}
\end{figure}

DeepONet \cite{lu_deeponet_2019} is an operator-learning architecture motivated by the universal approximation theorem for nonlinear operators. Unlike U-Net and FNO, which represent the solution operator implicitly through a sequence of network layers, DeepONet approximates the operator through two subnetworks, referred to as the branch network and the trunk network. An illustration of the architecture is shown in Fig. \ref{fig:deeponet_arch}.

The branch network receives evaluations of the input function on a set of sensor locations $X = \{x_1, \ldots,x_m\}$ and computes a latent feature vector
\begin{equation}
	b(a|_X;\theta_b)\in \mathbb{R}^p.
\end{equation}
The trunk network receives the evaluation location $y\in\mathbb{R}^{d}$ and produces a second feature vector
\begin{equation}
	t(y,;\theta_t)\in \mathbb{R}^p.
\end{equation}
The operator evaluation is obtained by combining the branch and trunk features through an inner product,
\begin{equation}
	u(y) = \mathcal{G}(a)(y) = \sum_{i=1}^p b_i(a|_X; \theta_b)t_i(y;\theta_t) + \beta,
\end{equation}
which can be interpreted as a learned low-rank decomposition of the solution operator. Here, $\beta$ is a trainable bias parameter.

Since the evaluation location $y$ is supplied directly to the trunk network, the learned operator can be evaluated at arbitrary spatial locations and is therefore not tied to a particular output discretization. Within the present framework, DeepONet serves as a surrogate local solver by approximating the mapping from a local right-hand side to the corresponding local solution.

\begin{figure}[h]
	\vspace{-1.3em}
	\includegraphics[width=\linewidth]{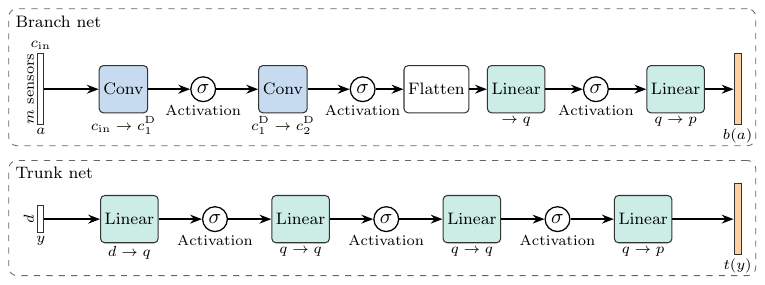}
	\vspace{-1.9em}
	\caption{ Visualization of the branch and trunk network architecture used in this paper. The input size of the branch network is $m$ with $c_{in}$ channels. The input size of the trunk network is $d$. $c_i^D$, $i=1,2$ are the channel sizes in different convolutional layers. The variables $q,p$ are the width for the fully connected layers.}
	\label{fig:deeponet_branch_trunk}
	\vspace{-1.0em}
\end{figure}
The branch and trunk network architectures used in this work are shown in Fig. \ref{fig:deeponet_branch_trunk}. The branch network consists of two convolutional layers followed by fully connected layers, while the trunk network is implemented as a multilayer preceptron. For all experiments, we have $c_{in}=c_{out}=1$. The convolution layers use $c_1^D=16$ and $c_2^D=32$ channels with $5\times5$ kernels and stride 2. The latent feature dimension is $p=128$, and all fully connected layers use width $q=256$. The input function is sampled at $m=29\times29$ sensor locations. GELU is used as the activation function.

\subsection{Adaption to different subdomains}

The three surrogate models differ in their ability to accommodate varying subdomain resolutions. Since U-Net and FNO are constructed entirely from convolutional operators, they can be applied directly to inputs with different spatial resolutions. In contrast, the branch network of the DeepONet implementation considered here is trained using a fixed number of input sensor locations. Therefore, when a subdomain contains a different number of degrees of freedom, the input field is first interpolated to the training resolution using bilinear interpolation before being passed to the network. Because the trunk network evaluates the solution through the spatial coordinates, the predicted solution may subsequently be evaluated at arbitrary output locations and is not restricted to the training resolution.

Both FNO and DeepONet explicitly incorporate spatial coordinates as part of the network input. When these architectures are used as surrogate subdomain solvers, we seek a learned operator that depends on the local geometry of a subdomain rather than its position within the global domain. Therefore, the coordinates associated with each subdomain are normalized to the unit square before being supplied to the network. This normalization allows a single trained model to be applied to subdomains located at different positions  in the computational domain.

\section{Numerical experiments}
\label{sec:experiments}

In this section, we present a comprehensive evaluation of the proposed neural-network-based subdomain solvers.
We consider Poisson's equation with homogeneous Dirichlet boundary condition on the unit square $\Omega = [0,1]^2$, so:
\begin{align*}
	&-\Delta u (x,y) = f(x,y),   &(x,y)&\in\Omega\setminus\partial \Omega,\\
	&u(x,y) = 0,   &(x,y)&\in\partial \Omega.
\end{align*}
\begin{table}[h]
	\vspace{-0.5em}
	\caption{Overview of the numerical experiments.}
	\label{tab:numerical_overview}
	\vspace{-0.7em}
	\small
	\begin{tabularx}{\linewidth}{@{}>{\hsize=0.5\hsize\raggedright\arraybackslash}X>{\hsize=1.25\hsize\raggedright\arraybackslash}X>{\hsize=1.65\hsize\raggedright\arraybackslash}X>{\hsize=0.6\hsize\raggedright\arraybackslash}X@{}}
		\toprule
		Section              & Objective                                                      & Numerical experiments                                                       & Results   \\ \midrule
		\multirow{3}{=}{4.1} & \multirow{3}{=}{Training and prediction accuracy}              & Training-data distribution and visualization                                & Fig. \ref{fig:overall_norm}–\ref{fig:gmres_mode12_samples} \\
		&                                                                & Training and validation losses                                              & Fig. \ref{fig:training_loss}    \\
		&                                                                & Prediction accuracy and comparison of CG- and GMRES-generated training data & Table \ref{tab:prediction_accuracy}   \\ \midrule
		\multirow{3}{=}{4.2} & \multirow{3}{=}{Effectiveness as subdomain solvers}            & FGMRES convergence on training and validation datasets                      & Table \ref{tab:iterations_training_validation}   \\
		&                                                                & Eigenmode response of the trained networks                           & Fig. \ref{fig:eigenvec_accuracy}   \\
		&                                                                & Effect of Jacobi presmoothing                                               & Table \ref{tab:change_jacobi}   \\ \midrule
		\multirow{4}{=}{4.3} & \multirow{4}{=}{Generalization across problem configurations}  & Different mesh resolutions                                                  & Table \ref{tab:iterations_subdomain_size}   \\
		&                                                                & Different finite-element discretizations (P2 and Q1)                        & Table \ref{tab:discretizations}   \\
		&                                                                & Neumann boundary conditions                                                 & Table \ref{tab:mixed_bc_pre5}   \\
		&                                                                & Nonhomogeneous Dirichlet boundary conditions                                & Table \ref{tab:iterations_gaussian_bc}   \\ \midrule
		\multirow{4}{=}{4.4} & \multirow{4}{=}{Generalization across partitioning strategies} & Structured and irregular partitions                                         & Fig. \ref{fig:partitions}   \\
		&                                                                & Different overlap widths                                                    & Table \ref{tab:change_overlap}   \\
		&                                                                & Different numbers of subdomains                                             & Table \ref{tab:iterations_nsub}   \\
		&                                                                & Different partitioning strategies, including METIS                          & Table \ref{tab:change_partition}  \\ \bottomrule
	\end{tabularx}
	\vspace{-1.3em}
\end{table}
The forcing term is chosen as $f(x,y)=(n_1^2+n_2^2)\pi^2\sin(n_1\pi x)\sin(n_2\pi y)$, for which the exact solution is $u(x,y) = \sin(n_1\pi x) \sin(n_2\pi y)$. For the numerical discretization, we first construct a structured mesh over $\Omega$ and then divide each quadrilateral element into two triangular elements. The resulting mesh is used to discretize the PDE with continuous piecewise linear finite elements. Different problem instances are generated by varying the parameters $n$ and $m$, thereby producing solutions with different spatial frequencies.

The numerical experiments are designed to assess both the approximation quality of the learned models and their effectiveness when integrated into an additive Schwarz preconditioning framework. We first construct the training dataset, train the neural networks, and evaluate their prediction accuracy on local subdomain problems. We then investigate their performance as subdomain solvers by examing the convergence behavior of FGMRES~\cite{saad_flexible_1993}. To better understand the observed convergence characteristics, we analyze the network predictions on the eigenvectors of the local inverse operator and show that the learned models are more effective at approximating low-frequency modes than high-frequency modes. Based on this observation, we introduce a Jacobi pre-smoother and demonstrate its effectiveness in improving the robustness of the neural-network-based subdomain solvers. Next, we evaluate the generalization capability of the trained models on a variety of unseen problem settings, including different subdomain sizes, boundary conditions, and finite element discretizations. Finally, we consider more practical domain decomposition scenarios involving different partitioning strategies which could involve irregular subdomain geometries, varying overlap widths, and different number of subdomains. Table \ref{tab:numerical_overview} shows the overview of this section. Table \ref{tab:hyperparameters} shows the overview of the hyperparameters.

\begin{table}[h]
	\vspace{-0.5em}
	\caption{Summary of notation and hyperparameters used in this work. The last column shows where the notations first occurs.}
	\vspace{-0.7em}
	\label{tab:hyperparameters}
	\small
	\resizebox{\linewidth}{!}{\begin{tabular}{@{}lllc@{}}
		\toprule
		Category                              & Symbol    & Description                                    & Section \\ \midrule
		\multirow{3}{*}{U-Net}                & $c_{in}$  & Number of input channels                       & \ref{subsec:unet}     \\
		& $c_i$     & Number of channels at level $i$                & \ref{subsec:unet}     \\
		& $c_{out}$ & Number of output channels                      & \ref{subsec:unet}     \\ \midrule
		\multirow{2}{*}{FNO}                  & $c_v$     & Number of channels in Fourier blocks           & \ref{subsec:fno}     \\
		& $L$       & Number of Fourier blocks                       & \ref{subsec:fno}    \\ \midrule
		\multirow{4}{*}{DeepONet}             & $c_i^D$   & Number of channels in the branch network       & \ref{subsec:don}     \\
		& $p$       & Latent feature dimension                       & \ref{subsec:don}     \\
		& $q$       & Width of fully connected layers                & \ref{subsec:don}     \\
		& $m$       & Number of branch input sensors                 & \ref{subsec:don}     \\ \midrule
		Data generation                       & $n_i$     & Parameter controlling training-data generation & \ref{sec:experiments}      \\ \midrule
		\multirow{4}{*}{Domain decomposition} & $S$       & Number of mesh points per subdomain            & \ref{subsec:training}     \\
		& $\delta$  & Overlap width                                  & \ref{subsec:training}     \\
		& $n_{sub}$ & Number of subdomains                           & \ref{subsec:training}     \\
		& $h$       & Mesh size                                      & \ref{subsec:training}     \\ \midrule
		\multirow{2}{*}{Jacobi smoothing}     & $k$       & Number of Jacobi iterations                    & \ref{subsec:subdomain_solver}     \\
		& $\omega$  & Jacobi relaxation parameter                    & \ref{subsec:subdomain_solver}     \\ \bottomrule
	\end{tabular}}
\vspace{-1.5em}
\end{table}

\subsection{Training of the networks}
\label{subsec:training}

During the data generation stage, we choose $n_1$ and $n_2$ to be each an integer in the interval  $[0,12]$, resulting in a total of 144 problem configurations. 
The training data are collected during the solution of these problems using either the ASM preconditioned Conjugate Gradient (CG) or GMRES method. At each Krylov iteration, local subdomain inputs and the corresponding outputs of the exact subdomain solver are recorded as training samples. Since data is gathered from all subdomains throughout the iterative solution process, the total number of available training samples grows with both the number of subdomains and the number of Krylov iterations required for convergence, allowing a large training dataset to be generated from a relatively small number of PDE solves. For the training process, we construct the training datasets consisting of $89\,284$ or $93\,450$ samples and the validation datasets consisting of $1\,975$ samples for the CG- and GMRES-based approaches, respectively. 

\begin{figure}[h]
	\vspace{-1.0em}
	\includegraphics[width=\linewidth]{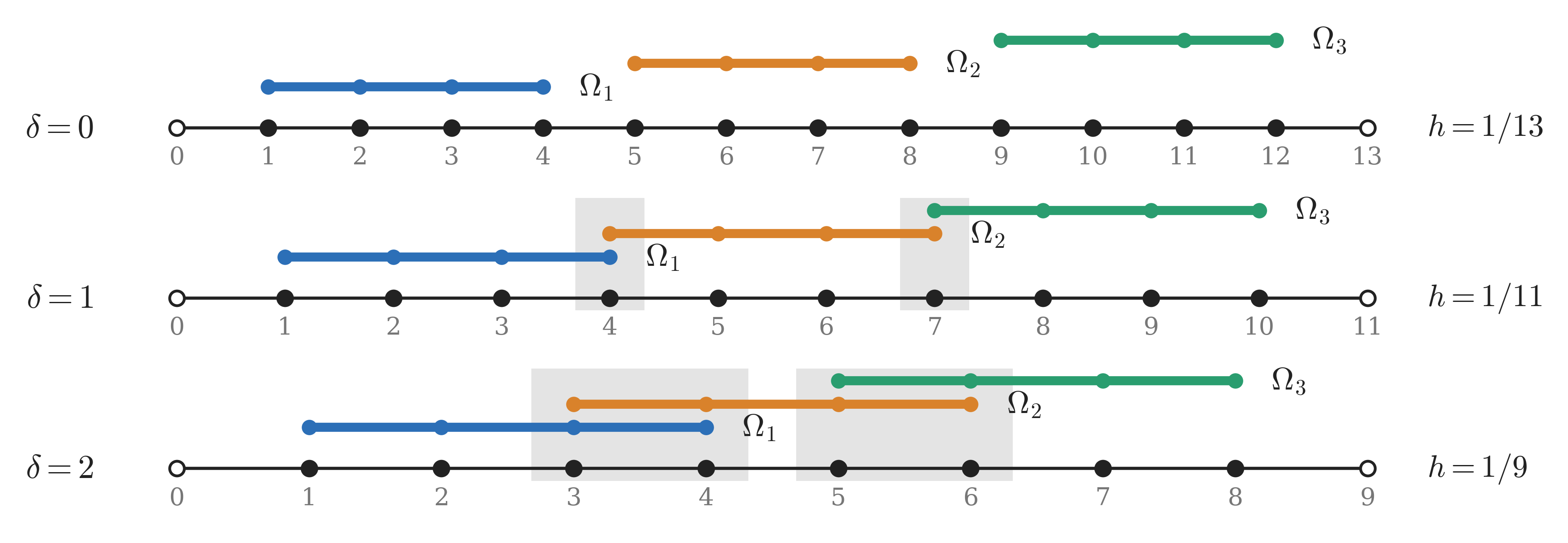}
	\vspace{-1.7em}
	\caption{An 1D example for illustrating the partition strategy used in the generating of the training data with $S=4$,  $n_{sub}=3$ and $\delta$ ranging from 0 to 2.}
	\label{fig:1d_partition}
	\vspace{-1.0em}
\end{figure}

To improve the efficiency of the training procedure, we use a specific 
partition strategy that generates subdomains with identical sizes. Let $S$ denote the number of mesh points in each subdomain, $\delta$ 
the overlap size and $n_{sub}$ the number of subdomains. These parameters uniquely determine the size of the underlying global mesh. To illustrate the partition strategy, let us first consider the one-dimensional case. The $i$-th subdomain $\Omega_i$ is defined as 
\begin{equation}
	\Omega_i = [1 + (i-1) (S - \delta), iS - (i-1)\ \delta].
\end{equation}
Note that when constructing the subdomains, Dirichlet boundary points are excluded from the local problems. Under this partition strategy, the global mesh contains of $(n_{sub} - 1)(S - \delta) + S + 2$ grid points in total. Fig. \ref{fig:1d_partition} illustrates the resulting decomposition for $S=4$ and $n_{sub}=3$ with the overlap size ranging from 0 to 2.

\begin{figure}[h]
	\includegraphics[width=\linewidth]{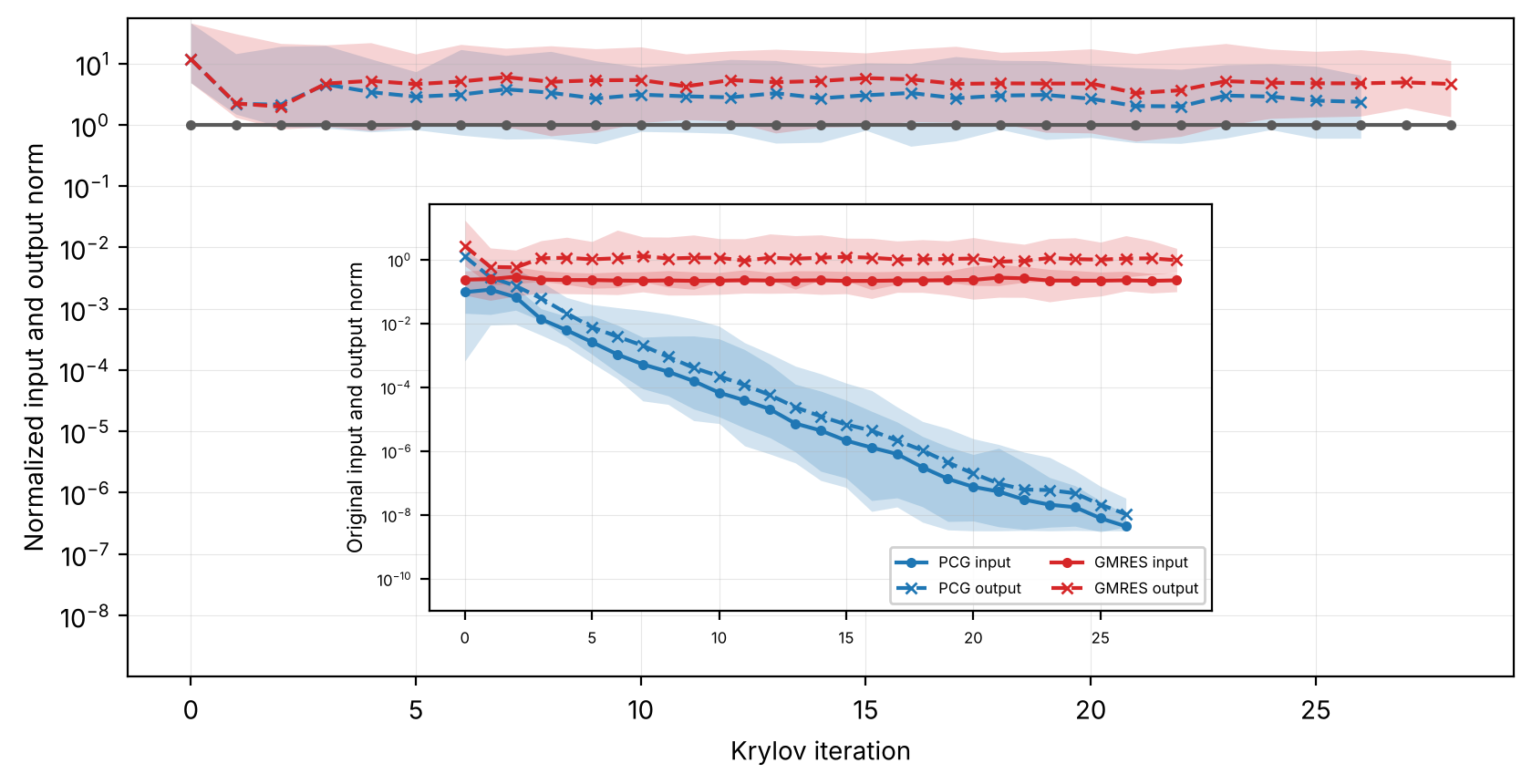}
	\vspace{-2.2em}
	\caption{The norm of the input and target vector on the subdomains during the Krylov iteration generated by CG and GMRES.  The subfigure shows the norm of the input (in dashed curves with symbol x) and output (in solid curves with symbol o) generated by CG (blue), and GMRES (red). The top curves show the norm of the normalized input and output using the input's norm. The shade area show the range of all the training samples at that Krylov iteration.}
	\label{fig:overall_norm}
	\vspace{-1.3em}
\end{figure}

We choose $n_{sub} = 5$, $S = 29\times29$, and $\delta=6$. The resulting mesh size is $h=1/122$. The stopping criterion for the Krylov subspace method is a relative tolerance of $10^{-8}$ for all computations in this paper. Two datasets are generated using CG and GMRES. Fig. \ref{fig:overall_norm} compares the norm of the input and output vectors used to construct the training dataset. For CG, each training sample consists of a local residual and its corresponding preconditioned residual, whereas for GMRES, the input and output are given by a local Krylov basis vector and its preconditioned counterpart, respectively. A significant difference can be observed between the datasets generated by the two Krylov methods. For CG (blue curves), both the input and output norms decrease as the iteration progresses and span approximately eight orders of magnitude, from $\mathcal{O}(1)$ to $\mathcal{O}(10^{-8})$. This behavior reflects the convergence of the residual toward zero. In contrast, for GMRES (red curves), the norms remain nearly constant throughout the iterations because the training samples are derived from orthonormal Krylov basis vectors. Since the norms are computed locally on each subdomain rather than globally, their values are generally less than one but remain of comparable magnitude across iterations. The shaded region indicate the range of values observed among all subdomain samples. To improve the robustness of the training process, each input-output pair is normalized using the norm of the input vector. Specifically, both the input and target vectors are divided by the norm of the corresponding input vector. The normalized data are shown in the upper part of the figure.

\begin{figure}[h]
	\vspace{-0.5em}
	\includegraphics[width=\linewidth]{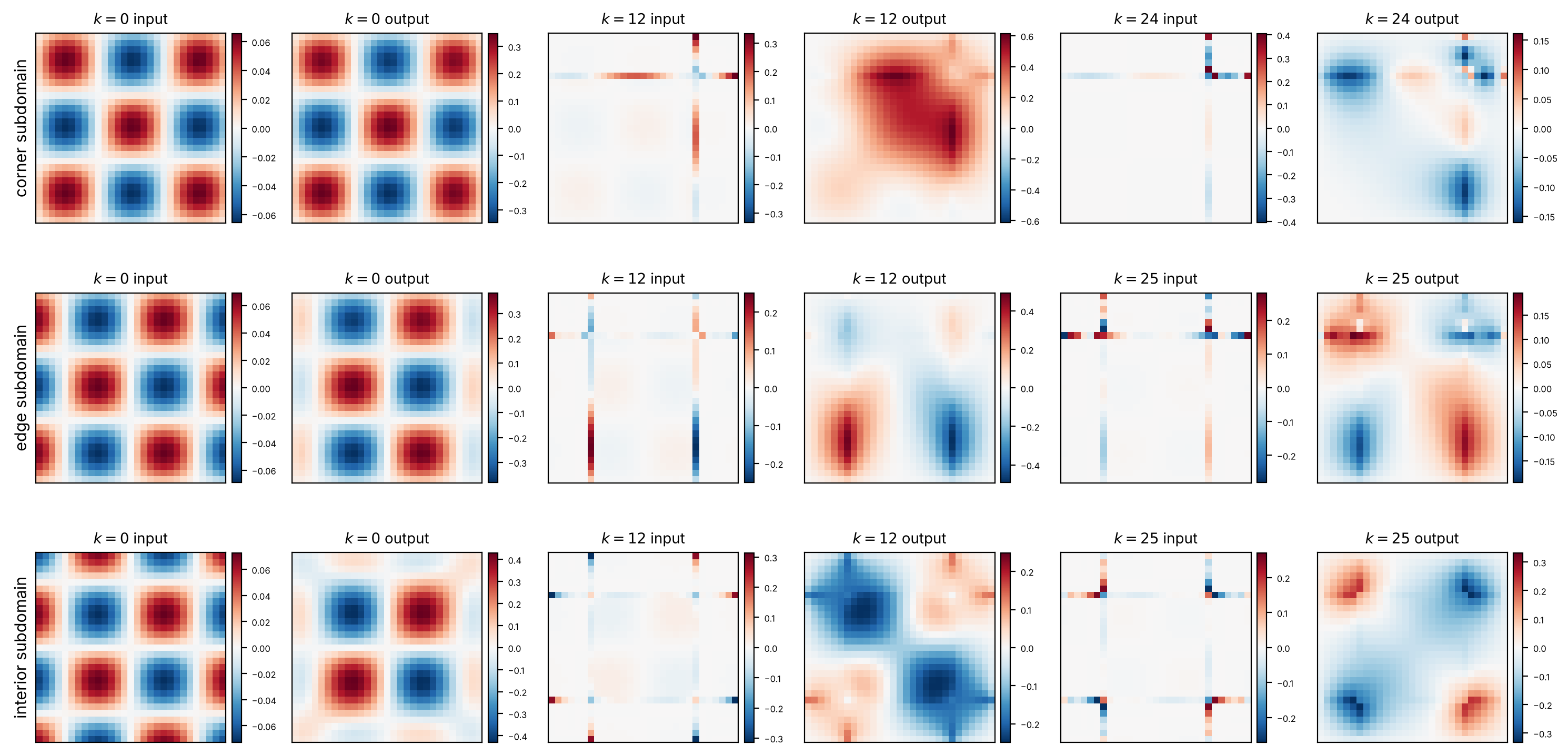}
	\vspace{-1.7em}
	\caption{Several training samples generated using {\bf CG} for the case $n_1,n_2=12$. The top row is one example from the subdomain that involve two Dirichlet boundaries, the second row is one example from the subdomain that involve one Dirichlet boundary and the bottom row is one example from the interior subdomain. The columns show the input/output patter at different Krylov iterations.}
	\label{fig:cg_mode12_samples}
	\vspace{-1.0em}
\end{figure}

\begin{figure}[h]
	\vspace{-1.2em}
	\includegraphics[width=\linewidth]{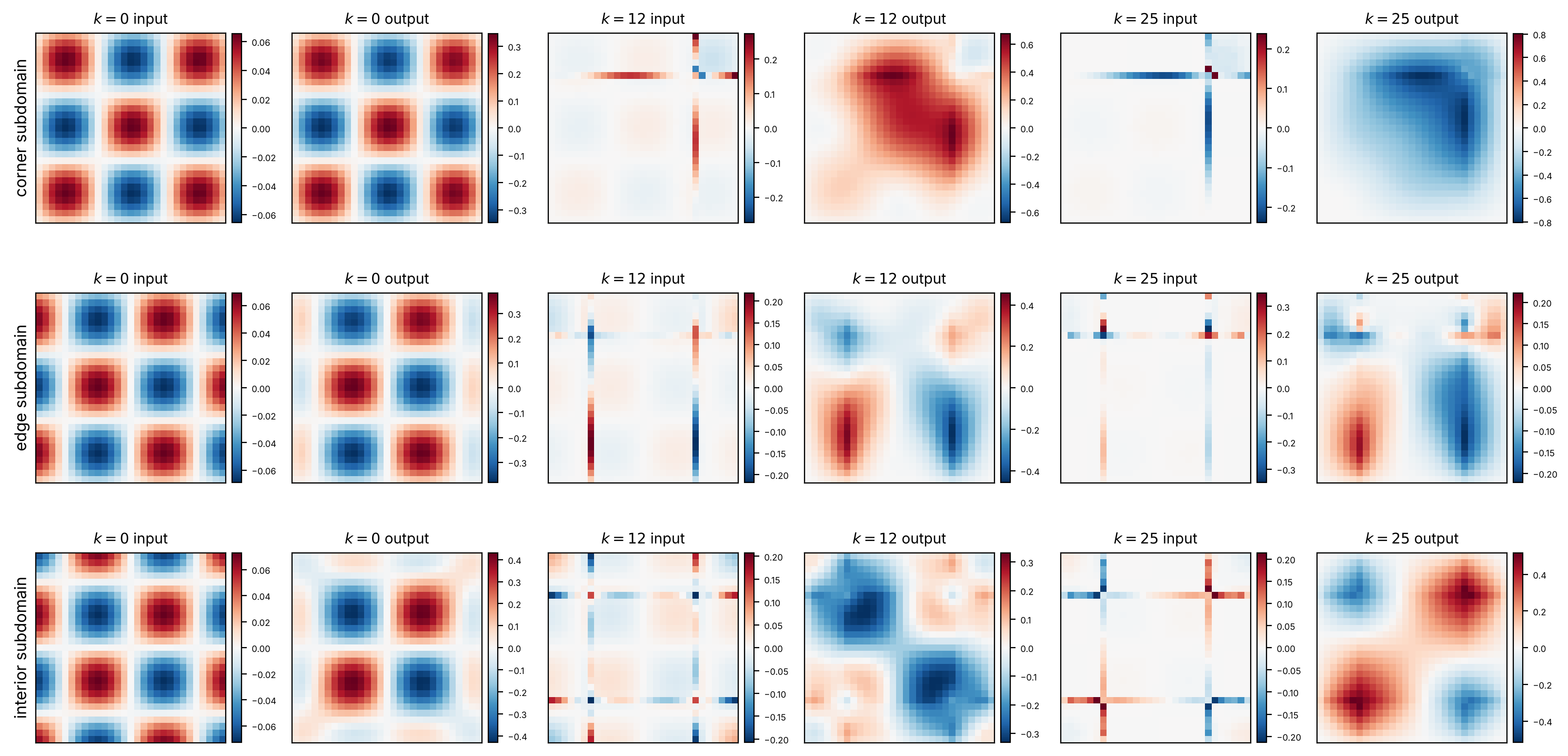}
	\vspace{-1.7em}
	\caption{Several training samples generated using {\bf GMRES} for the case $n_1,n_2=12$. The top row is one example from the subdomain that involve two Dirichlet boundaries, the second row is one example from the subdomain that involve one Dirichlet boundary and the bottom row is one example from the interior subdomain. The columns show the input/output patter at different Krylov iterations.}
	\label{fig:gmres_mode12_samples}
	\vspace{-1.7em}
\end{figure}

Fig. \ref{fig:cg_mode12_samples} and \ref{fig:gmres_mode12_samples} show representative normalized training samples generated from CG and GMRES. Samples are taken from  the first, middle, and final iterations ($k = 0,12,25$) and from corner, edge, and interior subdomains. Although the two Krylov methods generate their training pairs from different vectors, namely residuals for CG and orthonormal basis vectors for GMRES, the resulting local input-output mappings exhibit remarkably similar spatial structures. This observation suggests that the neural networks are exposed to comparable local solution patterns in both cases, which helps explain the similar training behavior observed in later experiments.


\begin{figure}[h]
	\vspace{-0.7em}
	\includegraphics[width=\linewidth]{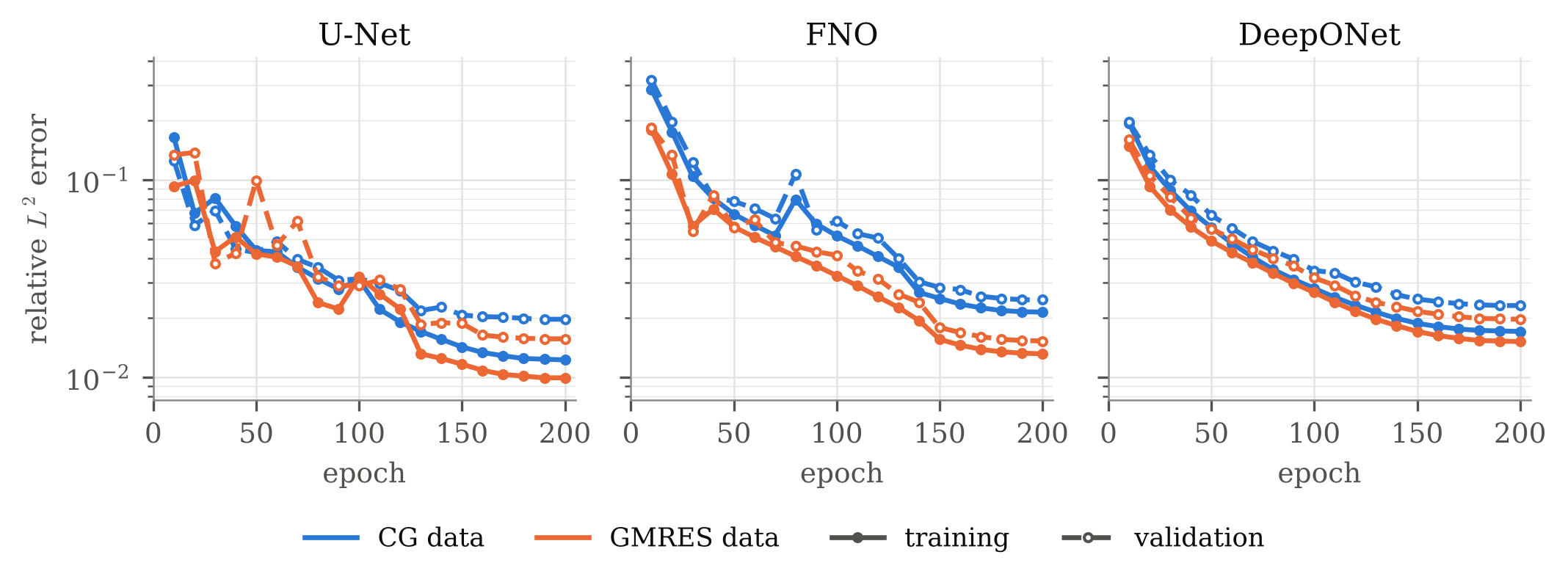}
	\vspace{-2.2em}
	\caption{The training and validation loss history for the three networks when using different training datasets.}
	\label{fig:training_loss}
	\vspace{-1.2em}
\end{figure}

The normalized input-output pairs are then used to train the U-Net, FNO, and DeepONet architectures.
All three networks are trained using the mean relative $l^2$-loss \vspace{-1em}
\begin{equation}
	\mathcal{L} = \frac{\| u_{pred} - u_{target} \|_2}{\|u_{target} \|_2},
\end{equation}
where $u_{pred}$ and $u_{target}$ denote the predicted and target solutions, respectively.
Training is performed using the AdamW optimizer~\cite{loshchilov_decoupled_2019} 
with a learning rate of $2\times10^{-3}$ and a weight decay of $10^{-4}$. A cosine annealing scheduler is employed to adjust the learning rate throughout the training. All the three networks are trained for 200 epochs. 
Pytorch 1.12.1 is used for implementing all the three networks which are trained on an NVIDIA V100 GPU. Unless otherwise stated, the same training configuration is used throughout all experiments. 
The same optimizer, learning-rate schedule, and training configuration are employed for all three networks. Despite their different architectures, the models achieved a similar final loss on both training and validation datasets; the corresponding training and validation loss histories are presented in Fig. \ref{fig:training_loss}.

Since the monitored loss function is defined as the mean relative $l^2$-error, the final loss value directly measures the relative prediction error of the network. At the end of training, all three architectures achieve an error of approximately $1\%$ in the relative $l^2$-norm. The blue curves correspond to networks trained using the CG-generated dataset, whereas the orange curves correspond to networks trained using the GMRES-generated dataset. The convergence histories obtained from the two datasets are remarkably similar for all three architectures, both in terms of convergence rate and final accuracy. Furthermore, all six trained models reach comparable validation errors when training is terminated, indicating that the choice of Krylov method has only little influence on the learnability of the resulting local subdomain mappings.

\begin{table}[h]
	\centering
	\caption{The prediction accuracy of the trained network under two error metrics (mean $\pm$ maximum deviation from the mean over all samples of the set).}
	\vspace{-0.7em}
	\resizebox{\linewidth}{!}{
		\begin{tabular}{r|r|ll|ll}
			\hline
			\multirow{2}{*}{Krylov} & \multirow{2}{*}{Network} & \multicolumn{2}{c|}{Error Metric 1 ($l^2$-error)} & \multicolumn{2}{c}{Error Metric 2 (see (\ref{eq:em2}))}\\ \cline{3-6} 
			&                          & Training set     & Validation set   & Training set     & Validation set   \\ \hline
			\multirow{3}{*}{CG}            & U-Net                    & 1.23\%$\pm$7.64\%   & 1.96\%$\pm$21.80\%   & 3.95\%$\pm$8.16\%   & 4.04\%$\pm$6.96\%   \\
			& FNO                      & 2.13\%$\pm$21.95\%   & 2.46\%$\pm$17.08\%   & 17.23\%$\pm$215.80\%   & 18.46\%$\pm$213.77\%   \\
			& DeepONet                 & 1.71\%$\pm$37.73\%   & 2.30\%$\pm$18.98\%   & 14.87\%$\pm$82.17\%   & 18.53\%$\pm$59.98\%   \\ \hline
			\multirow{3}{*}{GMRES}         & U-Net                    & 0.99\%$\pm$6.09\%   & 1.56\%$\pm$22.08\%   & 3.87\%$\pm$7.14\%   & 3.96\%$\pm$3.90\%   \\
			& FNO                      & 1.31\%$\pm$13.82\%   & 1.52\%$\pm$9.69\%   & 15.76\%$\pm$150.24\%   & 16.21\%$\pm$103.68\%   \\
			& DeepONet                 & 1.51\%$\pm$30.71\%   & 1.96\%$\pm$15.71\%   & 20.33\%$\pm$77.01\%   & 23.37\%$\pm$72.08\%   \\ \hline
	\end{tabular}}
	\label{tab:prediction_accuracy}
	\vspace{-1.2em}
\end{table}
 
Additionally, we evaluate the accuracy of the trained networks using different metrics. Table \ref{tab:prediction_accuracy} summarizes the prediction accuracy of the six trained models on both the training and validation datasets. Two error metrics are considered. The first metric is the mean relative $l^2$-error, which is the same quantity monitored during training. To further assess the quality of the prediction from the perspective of the underlying linear system, we additionally consider the residual-based metric
\begin{equation}
	\text{Error Metric 2} = \frac{\|r - A u_{pred}\|_2}{\|r\|_2}
		\label{eq:em2}
\end{equation}
where $r$ denotes the network input and $u_{pred}$ is the predicted solution. Compared with the mean relative $l^2$-error, the residual-based metric yields larger errors for all six models. The increase is particularly large for the FNO and DeepONet architectures, whose errors increase by approximately one order of magnitude on both the training and validation datasets. In contrast, the corresponding errors for the U-Net increase by only a factor of about two. Similar behavior is observed for both the CG-generated and GMRES-generated datasets. These results indicate that although all three architectures achieve comparable accuracy in terms of the relative $l^2$-error, the U-Net produces predictions that more faithfully satisfy the local linear systems. Consequently, the U-Net exhibits superior performance with respect to the residual-based metric and appears to provide a more suitable approximation of the local ASM solver.

\subsection{Neural networks as the subdomain solvers}
\label{subsec:subdomain_solver}
In the following test, we set the restart of the FGMRES method to 200, the initial guess is set to be 0, the stopping condition is the relative tolerance $10^{-6}$. When applying the two level preconditioner, the coarse mesh size is approximately $8h$.

Although the prediction accuracy provides useful information about the quality of the learned local solver, it does not directly indicate its effectiveness as a subdomain solver in the ASM preconditioner. From the perspective of the overall linear solve, the quantity of primary interest is the convergence behavior of the outer Krylov iteration. To evaluate this, Table \ref{tab:iterations_training_validation} summarizes the number of FGMRES iterations required when the exact subdomain solves are replaced by the trained neural networks. Since the neural-network approximation introduces a nonlinear operator and therefore the preconditioner might vary slightly between iterations, FGMRES is used in place of standard GMRES.

\begin{table}[h]
	\vspace{-1.0em}
	\caption{The number of FGMRES iterations (mean $\pm$ maximum deviation) with the trained networks as ASM local solvers, evaluated on the training dataset ($1\le n_1,n_2\le 12$) and on the enlarged validation dataset ($13\le n_1,n_2\le 15$). * : not converged within the iteration limit. In the column {\bf data} it is specified wether the training data comes from CG or GMRES method with ASM preconditioner.}
	\vspace{-0.7em}
	\resizebox{\linewidth}{!}{
		\begin{tabular}{c|c|c|ccccc}
			\hline
			Dataset & & Data & None & ASM(LU) & ASM(UNet) & ASM(FNO) & ASM(DeepONet) \\ \hline
			\multirow{4}{*}{Training}   & \multirow{2}{*}{1 Level} & CG    & $125.9\pm39.1$ & $20.0\pm4.0$ & $31.7\pm6.7$ & $46.7\pm11.3$ & 500* \\
			&                          & GMRES & $125.9\pm39.1$ & $20.0\pm4.0$ & $29.9\pm7.1$ & $46.6\pm9.6$  & 500* \\ \cline{2-8}
			& \multirow{2}{*}{2 Level} & CG    & -              & $15.2\pm1.2$ & $16.0\pm1.0$ & $29.6\pm2.4$  & 500* \\
			&                          & GMRES & -              & $15.2\pm1.2$ & $15.8\pm1.2$ & $28.8\pm2.2$  & 500* \\ \hline
			\multirow{4}{*}{Validation} & \multirow{2}{*}{1 Level} & CG    & $88.2\pm4.2$   & $17.9\pm1.9$ & $30.2\pm0.8$ & $43.2\pm1.2$  & 500* \\
			&                          & GMRES & $88.2\pm4.2$   & $17.9\pm1.9$ & $30.2\pm1.2$ & $42.8\pm2.8$  & 500* \\ \cline{2-8}
			& \multirow{2}{*}{2 Level} & CG    & -              & $14.1\pm0.9$ & $15.0\pm0.0$ & $28.0\pm0.0$  & 500* \\
			&                          & GMRES & -              & $14.1\pm0.9$ & $15.0\pm0.0$ & $27.7\pm0.7$  & 500* \\ \hline
	\end{tabular}}
	\label{tab:iterations_training_validation}
	\vspace{-1.3em}
\end{table}

Table \ref{tab:iterations_training_validation} summarizes the number of FGMRES iterations required when different subdomain solvers are employed within the ASM preconditioner. The second to fifth rows report the results for the 144 problem instances used to generate the training dataset. As expected, the ASM preconditioner with exact LU subdomain solves yields the smallest iteration counts and therefore serves as the reference performance. Among the learned subdomain solvers, both U-Net and FNO preserve the convergence of FGMRES, although additional iterations are required compared with the exact LU solves. The U-Net consistently outperforms the FNO and achieves iteration counts that are closer to those obtained with the exact solver. In contrast, the DeepONet-based preconditioner fails to provide effective convergence. For all test cases, the residual remains close to its initial value after 500 iterations, indicating that the learned subdomain operator does not provide a sufficiently accurate approximation for use within ASM. The sixth to the last row present the corresponding results for problem instances that are not included in the training set. The same qualitative behavior is observed: U-Net provides the best performance among the learned solvers, FNO remains effective but requires more iterations, DeepONet fails to converge, and the differences between CG- and GMRES-generated training datasets remain small.

The choice of training data generation method has only a minor influence on solver performance. Networks trained using CG-generated data and those trained using GMRES-generated data exhibit very similar iteration counts, which is consistent with the comparable prediction errors reported previously. In the following experiments, we only use the network trained with GMRES generated dataset to perform the following tests.

\begin{figure}[h]
	\includegraphics[width = \linewidth]{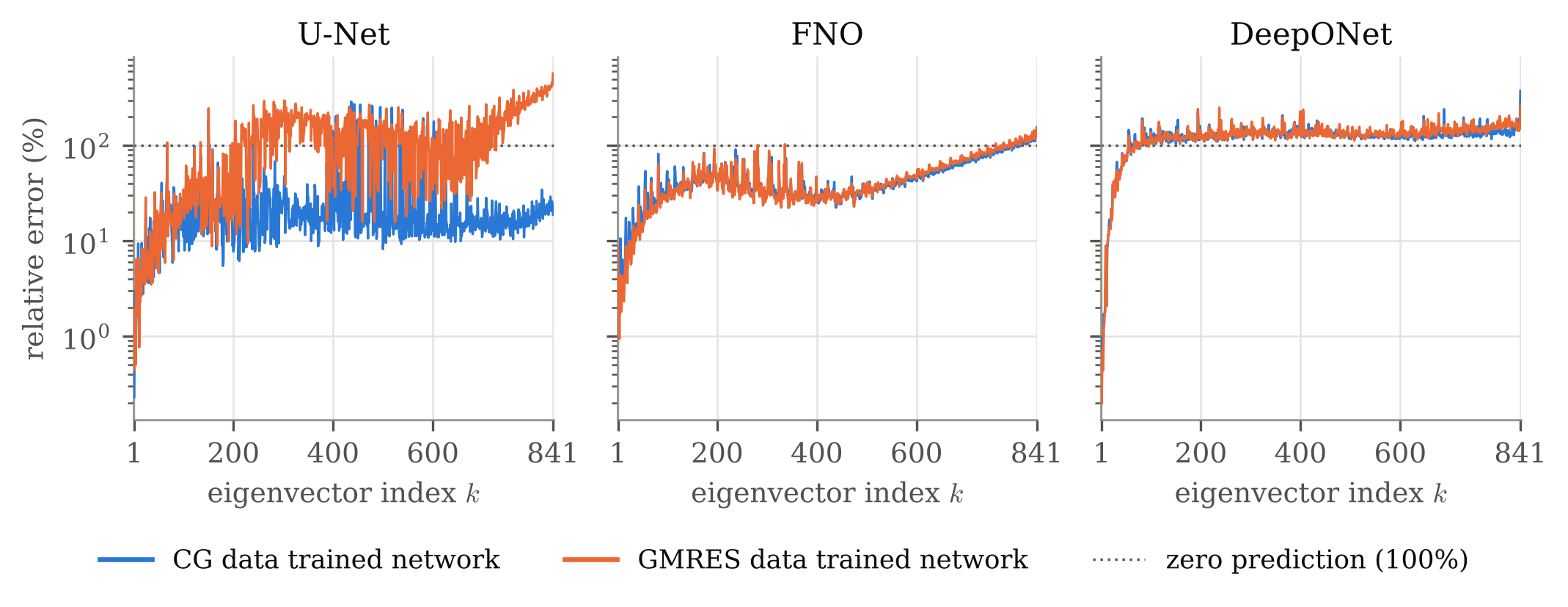}
	\vspace{-2.3em}
	\caption{The relative error for using six trained networks to predict the eigenvector of the local subdomain matrix.}
	\label{fig:eigenvec_accuracy}
	\vspace{-1.0em}
\end{figure}

Incorporating a coarse-level correction substantially improves convergence for all effective preconditioners. In particular, the number of iterations obtained with the U-Net becomes very close to those of the exact LU solver, while the FNO also benefits significantly from the additional coarse level. However, the coarse correction is insufficient to recover convergence for DeepONet, which still fails to converge within 500 iterations. The failure of DeepONet to produce an efficient ASM preconditioner suggests deficiencies in its approximation of certain spectral components of the local operator. To better understand this behavior, we examine the prediction accuracy of the trained networks on the eigenvectors of the local stiffness matrix. Since eigenvectors associated with larger eigenvalues correspond to increasingly oscillatory modes, these experiments allow us to assess the ability of each network to approximate both low- and high-frequency components of the local solution operator. The results are presented in Fig. \ref{fig:eigenvec_accuracy}.

Fig. \ref{fig:eigenvec_accuracy} provides a spectral view of the prediction accuracy of the three neural network architectures. All six networks achieve relative small errors for eigenvectors associated with the lowest eigenvalues, corresponding to smooth, low-frequency modes. However, the prediction accuracy deteriorates as the eigenvalue index increases and the eigenvectors become increasingly oscillatory. This effect is particularly significant for DeepONet, for which the prediction error exceeds 100\% for a large portion of the high frequency modes. These results help explain the convergence behavior observed in Table  \ref{tab:iterations_training_validation}. Within the ASM framework, the coarse-level correction is primarily responsible for reducing low-frequency errors, while the local subdomain solves are expected to effectively eliminate high-frequency components. Since the neural networks already provide accurate approximations for the smooth modes, the main deficiency lies in their treatment of the oscillatory modes, especially in the case of DeepONet. Motivated by this observation, we introduce a hybrid strategy that combines the neural network with a small number of damped Jacobi iterations. Since the Jacobi method is well known to act as an effective smoother for high-frequency error components, the combined approach aims to retain the strong low-frequency approximation provided by the neural network while improving the treatment of the oscillatory modes.

Consider solving the linear system $A_i u_i = b_i$ on the subdomain. We first perform $K$ damped Jacobi iterations to obtain an approximate solution $u_i^{(K)}$. Specifically, writing $D_i$ as the diagonal matrix from $A_i$, the iteration reads
\begin{equation}
	u_i^{(k+1)} = u_i^{(k)} + \omega D_i^{-1}(b - A_i u_i^{(k)}). \qquad k = 0, \ldots, K-1.
\end{equation}
We then employ the neural network to solve the residual equation $A_i x_i \approx b_i - A_i u_i^{K}$. The final solution is obtained by combining the two approximations $u_i \approx u_i^{K} + x_i$. During this process, we have two parameters $\omega$ and $K$ to be determined. In the following, we fix the $\omega=0.8$ for all the following tests.

\begin{table}[h]
	\vspace{-0.5em}
	\caption{The number of FGMRES iterations (mean $\pm$ maximum deviation) evaluated on the training dataset ($1\le n_1,n_2\le 12$) and an enlarged validation dataset ($3\le n_1,n_2\le 15$) with Jacobi($k$), $k=0,1,...,5,$ followed by the trained network as the ASM local solver, $\omega=0.8$. * : not converged within 500 iterations. If only 5 Jacobi steps are used as the subdomain solver, FGMRES converges at $104.6\pm26.7$ for 1 level method and $36.4\pm1.6$ for 2 level method.}
	\vspace{-0.7em}
	\label{tab:change_jacobi}
	\resizebox{\textwidth}{!}{%
		\begin{tabular}{lc|cccccc}
			\hline
			\multirow{2}{*}{}         & \multirow{2}{*}{}  & \multicolumn{6}{c}{Jacobi iterations} \\ \cline{3-8} 
			&                    & 0 & 1 & 2 & 3 & 4 & 5 \\ \hline
			\multirow{2}{*}{U-Net}    & 1 Level & $30.2\pm7.2$  & $29.2\pm6.8$ & $28.9\pm7.1$ & $28.7\pm7.3$ & $28.3\pm6.7$ & $28.1\pm6.9$ \\
			& 2 Level & $15.5\pm1.5$  & $15.3\pm1.7$ & $15.2\pm0.8$ & $15.2\pm1.2$ & $15.2\pm1.2$ & $15.2\pm1.2$ \\ \hline
			\multirow{2}{*}{FNO}      & 1 Level & $45.6\pm10.6$ & 500*         & $34.0\pm9.0$ & $31.0\pm8.0$ & $30.8\pm8.2$ & $30.0\pm8.0$ \\
			& 2 Level & $28.3\pm2.7$  & 500*         & $17.4\pm1.6$ & $18.1\pm1.9$ & $15.6\pm1.4$ & $15.5\pm1.5$ \\ \hline
			\multirow{2}{*}{DeepONet} & 1 Level & 500*          & $47.4\pm8.6$ & $35.2\pm6.8$ & $33.9\pm7.1$ & $31.4\pm7.6$ & $30.7\pm7.3$ \\
			& 2 Level & 500*          & $45.1\pm4.9$ & $29.0\pm3.0$ & $25.3\pm2.7$ & $22.3\pm1.7$ & $20.4\pm1.6$ \\ \hline
		\end{tabular}%
	}\vspace{-1.3em}
\end{table}

Table \ref{tab:change_jacobi} reports the number of FGMRES iterations when a prescribed number of Jacobi iterations is performed before applying the neural network as the local subdomain solver. Overall, the introduction of Jacobi smoothing improves the effectiveness of all learned preconditioners. As the number of Jacobi iterations increases, the required number of FGMRES iterations generally decreases for all the three network models. The most significant improvement is observed for DeepONet. Without Jacobi smoothing, the DeepONet-based preconditioner fails to converge within the prescribed limit of 500 FGMRES iterations. However, after introducing only a single Jacobi iteration, the solver converges in approximately 45 iterations. This dramatic improvement supports the conclusion drawn from the eigenvector analysis that the primary deficiency of DeepONet lies in its treatment of high-frequency error components. The Jacobi smoother effectively compensates for this deficiency, resulting a substantial enhancement of the preconditioner quality. As more Jacobi iterations are incorporated, the performance gap between the three network architectures becomes progressively smaller. This observation suggests that the Jacobi smoother successfully removes a portion of the high-frequency components that are difficult for the neural networks to approximate, allowing the learned models to focus primarily on the smoother components of the local solution operator.

Incorporating Jacobi smoothing improves the effectiveness of all three neural-network-based subdomain solvers. Based on these observations, we employ five Jacobi iterations before applying the neural network in all subsequent experiments. We then further evaluate the robustness of the proposed approach with respect to several factors, including the subdomain size, the different boundary conditions, the different discretizations and more importantly, the practical domain partition strategy.

\subsection{Generalization to different problems}
Table \ref{tab:iterations_subdomain_size} reports the number of FGMRES iterations for different subdomain mesh resolutions. For the one-level ASM preconditioner, the number of FGMRES iterations increases as the mesh resolution becomes finer for all local solvers. The exact LU solver consistently achieves the lowest iteration counts and exhibits the weakest dependence on the mesh resolution. Nevertheless, the three neural-network-based solvers remain effective when applied to mesh resolutions different from those used during training, demonstrating the learned mappings can be transferred across discretizations. Among the learned solvers, the U-Net provides the best performance, followed by DeepONet and FNO.

\begin{table}[h]
	\vspace{-0.5em}
	\caption{The number of FGMRES iterations (mean $\pm$ maximum deviation) evaluated on the training dataset ($1\le n_1,n_2\le 12$) and an enlarged validation dataset ($13\le n_1,n_2\le 15$) for increasing the subdomain mesh size $S$ (networks trained on $S=29\times29$). The mesh is partitioned into $5\times5$ subdomains. In the subdomain solver, 5 damped Jacobi steps ($\omega=0.8$) are applied before the network.}
	\vspace{-0.7em}
	\resizebox{\linewidth}{!}{
		\begin{tabular}{c|l|cccccc}
			\hline
			\multirow{2}{*}{}        & \multirow{2}{*}{\begin{tabular}[c]{@{}l@{}}Subdomain \\ solver\end{tabular}} & \multicolumn{6}{c}{Subdomain mesh size} \\ \cline{3-8} 
			&          & 29 & 45 & 60 & 75 & 90 & 120 \\ \hline
			\multirow{4}{*}{1 Level} & LU       & $19.5\pm4.5$ & $23.9\pm5.1$ & $26.7\pm5.3$ & $29.1\pm6.1$ & $31.1\pm8.1$ & $34.7\pm12.7$ \\
			& U-Net    & $28.1\pm6.9$ & $39.2\pm9.8$ & $53.8\pm14.8$ & $59.0\pm14.0$ & $74.6\pm18.4$ & $95.7\pm26.3$ \\
			& FNO      & $30.0\pm8.0$ & $55.8\pm14.2$ & $80.7\pm18.3$ & $107.4\pm28.6$ & $135.8\pm35.2$ & $196.3\pm65.7$ \\
			& DeepONet & $30.7\pm7.3$ & $43.9\pm9.1$ & $58.0\pm15.0$ & $73.3\pm14.7$ & $88.0\pm15.0$ & $147.0\pm32.0$ \\ \hline
			\multirow{4}{*}{2 Level} & LU       & $15.0\pm1.0$ & $15.2\pm1.2$ & $15.5\pm0.5$ & $15.8\pm1.2$ & $15.5\pm0.5$ & $15.6\pm1.6$ \\
			& U-Net    & $15.2\pm1.2$ & $15.3\pm1.3$ & $16.7\pm0.7$ & $15.9\pm0.9$ & $16.6\pm0.6$ & $16.9\pm0.9$ \\
			& FNO      & $15.5\pm1.5$ & $20.9\pm0.9$ & $24.8\pm0.8$ & $27.1\pm1.1$ & $28.8\pm0.8$ & $30.8\pm1.2$ \\
			& DeepONet & $20.4\pm1.6$ & $29.5\pm1.5$ & $37.4\pm1.6$ & $41.1\pm2.9$ & $43.4\pm2.6$ & $54.6\pm2.4$ \\ \hline
	\end{tabular}}
	\label{tab:iterations_subdomain_size}
	\vspace{-1.3em}
\end{table}

When a coarse correction is added to form a two-level ASM preconditioner, the dependence of iteration count on the mesh resolution is significantly reduced. Although the number of iterations still increases slightly as the mesh becomes finer, the increase is much smaller than that observed for the one-level method. In this setting, the performance of U-Net becomes very close to that of the exact LU solver. FNO also benefits substantially from the coarse correction and requires considerably fewer iterations than in the one-level case. DeepONet combined with a coarse grid also shows a large improvement among all the subdomain mesh sizes. These results indicate that the proposed neural-network-based local solvers, particularly U-Net possess a certain degree of discretization robustness and can be applied to meshes that differ from those used during training.

To investigate whether the trained networks learn the underlying subdomain solution operator rather than the characteristics of a particular discretization, we evaluate them as subdomain solvers on problems generated using different finite-element discretizations. Specifically, we consider both P2 and Q1 finite elements, which produce linear systems with substantially different sparsity patterns and local matrix structures. Table \ref{tab:discretizations} reports the corresponding FGMRES iteration counts when the trained networks are used as subdomain solvers. Despite the change in discretization, all three networks successfully yield convergent FGMRES iterations, indicating that the learned models capture the behavior of the subdomain solution operator rather than merely fitting a specific discretized operator. Furthermore, the three architectures exhibit comparable performance in terms of iteration counts, demonstrating a similar level of generalization across different discretizaion schemes.

\begin{table}[h]
	\centering
	\vspace{-1em}
	\caption{The number of FGMRES iterations (mean $\pm$ maximum deviation) for the P2 and Q1 discretizations (training data is generated using P1), evaluated on the training dataset ($1\le n_1,n_2\le 12$) and the enlarged validation dataset ($1\le n_1,n_2\le 12$), with Jacobi(5) ($\omega=0.8$) followed by the network as the ASM local solver.}
	\vspace{-0.7em}
	\begin{tabular}{cc|cccc}
		\hline
		&         & ASM(LU) & ASM(UNet) & ASM(FNO) & ASM(DeepONet) \\ \hline
		\multicolumn{1}{c|}{\multirow{2}{*}{P2}} & 1 Level & $19.0\pm3.0$ & $31.5\pm6.5$ & $33.9\pm8.1$ & $33.6\pm7.6$ \\
		\multicolumn{1}{c|}{}                    & 2 Level & $15.3\pm0.7$ & $16.9\pm1.1$ & $23.4\pm1.6$ & $22.4\pm1.6$ \\ \hline
		\multicolumn{1}{c|}{\multirow{2}{*}{Q1}} & 1 Level & $18.8\pm3.2$ & $28.5\pm6.5$ & $30.1\pm7.1$ & $29.2\pm6.2$ \\
		\multicolumn{1}{c|}{}                    & 2 Level & $14.6\pm1.6$ & $14.7\pm1.7$ & $15.0\pm1.0$ & $17.9\pm1.1$ \\ \hline
	\end{tabular}
	\label{tab:discretizations}
	\vspace{-1.3em}
\end{table}

Since the trained networks are intended to approximate the local PDE solution operator rather than a particular global problem configuration, they should ideally remain effective when applied to problems with different boundary conditions. To evaluate this capability, we consider Poisson's equation with a Neumann boundary condition imposed on the entire boundary except at $x=0$. Table \ref{tab:mixed_bc_pre5} reports the corresponding FGMRES iteration counts when the trained networks are used as subdomain solvers. Compared with the pure Dirichlet case, the introduction of Neumann boundary conditions leads to more challenging linear system, which is reflected in the increased number of iterations required for convergence. This trend can be observed for both one-level and two-level additive Schwarz preconditioners. Nevertheless, despite never being exposed to such boundary conditions during the training, all three networks successfully generalize to these unseen cases and yield convergent FGMRES iterations. For the one-level preconditioner, the change in boundary conditions results in a noticeable increase in the iteration count, whereas the impact is significantly smaller when a two-level preconditioner is employed. 

\begin{table}[h]
	\centering
	\vspace{-0.7em}
	\caption{The number of FGMRES iterations (mean $\pm$ maximum deviation) evaluated on the training dataset ($1\le n_1,n_2\le 12$) and enlarged validation dataset ($13\le n_1,n_2\le 15$) with Jacobi(5)  $(\omega=0.8)$ followed by the network as the ASM local solver. Mixed: $u=0$ on $x=0$ and Neumann conditions on the other three sides; Dirichlet: $u=0$ on all sides (as in training). }
	\vspace{-0.7em}
	\begin{tabular}{l|cc|cc}
		\hline
		\multirow{2}{*}{\begin{tabular}[c]{@{}c@{}}Subdomain \\ solver\end{tabular}} & \multicolumn{2}{c|}{1 Level} & \multicolumn{2}{c}{2 Level} \\ \cline{2-5}
		& Dirichlet & Mixed & Dirichlet & Mixed \\ \hline
		LU       & $19.5\pm4.5$ & $33.0\pm9.0$  & $15.0\pm1.0$ & $15.3\pm1.3$ \\
		U-Net    & $28.1\pm6.9$ & $68.0\pm10.0$ & $15.2\pm1.2$ & $18.9\pm0.9$ \\
		FNO      & $30.0\pm8.0$ & $71.5\pm15.5$ & $15.5\pm1.5$ & $19.1\pm1.1$ \\
		DeepONet & $30.7\pm7.3$ & $71.0\pm18.0$ & $20.4\pm1.6$ & $22.0\pm1.0$ \\ \hline
	\end{tabular}
	\label{tab:mixed_bc_pre5}
	\vspace{-1.0em}
\end{table}

Next, we consider Poisson's equation with nonhomogeneous Dirichlet boundary conditions, which are not included in the training dataset. To construct test cases with controllable localized features, we prescribe the analytical solution
\begin{equation}
	u(x,y) = \sum_{k=1}^N a_k e^{\left(-\frac{(x-x_k)^2}{\sigma_{x,k}^2} - \frac{(y - y_k)^2}{\sigma_{y,k}^2}\right)},
\end{equation}
with $N=10$ and the coefficients shown in Table \ref{tab:direchlet_coefficient}, then derive the corresponding source term and boundary conditions. This construction produces solutions containing localized Gaussian structures with varying amplitudes, positions, and length scales, which differ significantly form the sine and cosine modes used to generate the training data. 

\begin{table}[h]
	\centering
	\vspace{-1.0em}
	\caption{The coefficients used in the nonhomogeneous Dirichlet boundary condition test.}
	\vspace{-0.7em}
	\begin{tabular}{c|ccc}
		\hline
		$k$ & $a_k$ & $(x_k,y_k)$  & $(\sigma_{x,k},\sigma_{y,k})$ \\ \hline
		1   & 1     & (0.50,0.50)  & (0.3,0.3)                     \\
		2   & -1.2  & (0.30,0.70)  & (0.06,0.06)                   \\
		3   & 1.5   & (0.72,0.30)  & (0.04,0.1)                    \\
		4   & 0.8   & (0.20,0.25)  & (0.12,0.05)                   \\
		5   & -0.6  & (0.80,0.75)  & (0.08,0.15)                   \\
		6   & 2     & (0.55,0.85)  & (0.025,0.025)                 \\
		7   & 0.7   & (-0.05,0.50) & (0.15,0.25)                   \\
		8   & -0.9  & (1.05,0.40)  & (0.10,0.20)                   \\
		9   & 0.6   & (0.4,-0.05)  & (0.25,0.08)                   \\
		10  & -0.5  & (0.65,1.03)  & (0.20,0.06)                   \\ \hline
	\end{tabular}
	\label{tab:direchlet_coefficient}
	\vspace{-1.0em}
\end{table}

\begin{figure}[h]
	\centering
	\vspace{-0.7em}
	\includegraphics[width=0.7\linewidth]{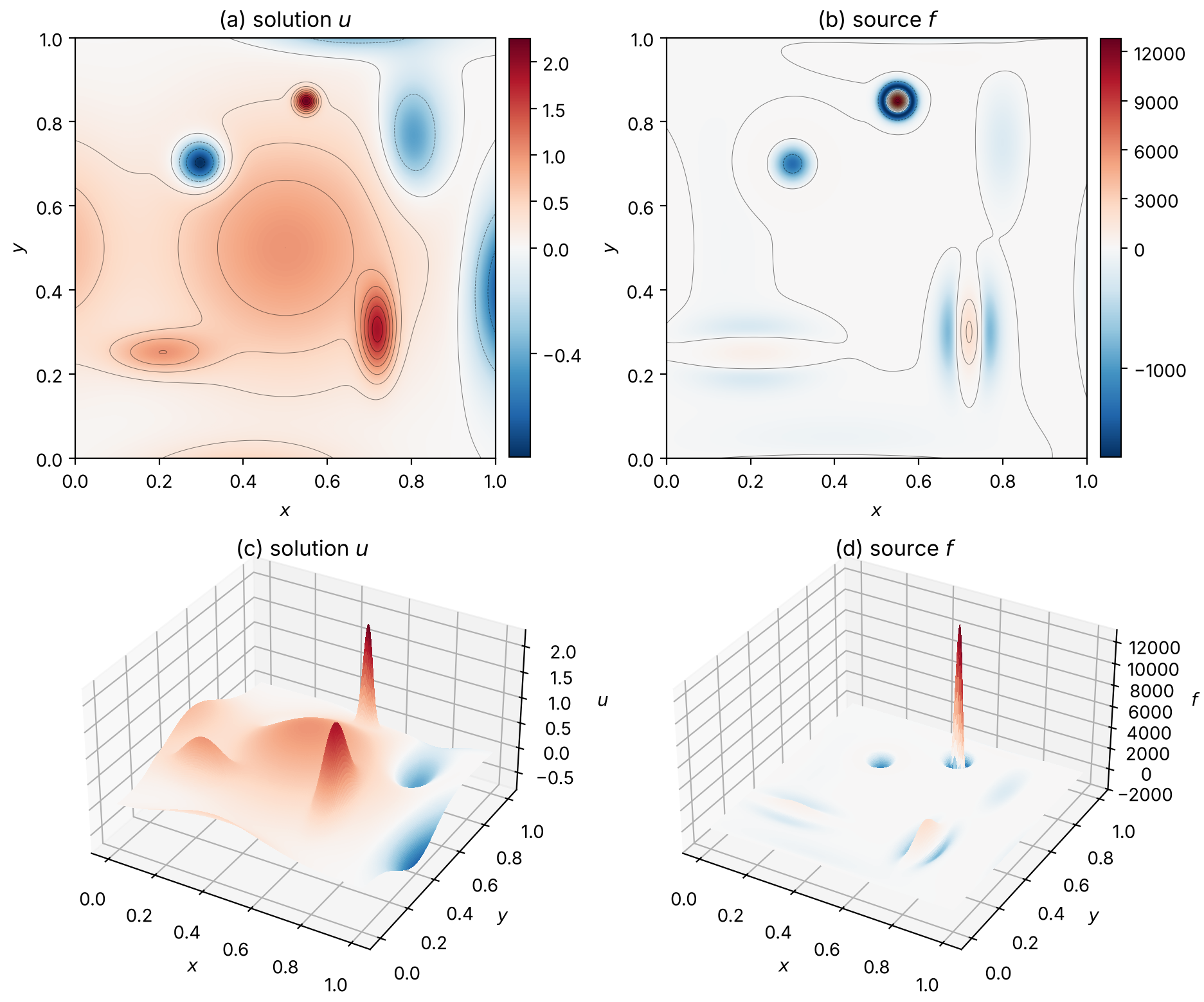}
	\vspace{-0.7em}
	\caption{The plot of the solution with nonhomogeneous boudary condition and its corresponding source term.}
	\label{fig:nonhomogeneous_dirichet}
	\vspace{-1.0em}
\end{figure}

Fig. \ref{fig:nonhomogeneous_dirichet} shows the resulting solution and source term used for the test. Compared with the training cases, the solution exhibits spatial features that are not present in the training dataset. Furthermore, the source term contains strong local variations, with a contrast of approximately $10^4$ between the largest and smallest magitudes, resulting in a more challenging test problem.

\begin{table}[h]
	\centering
	\vspace{-0.7em}
	\caption{The number of FGMRES iterations for the test problem with nonhomogeneous Dirichlet boundary conditions (10 Gaussian features), with Jacobi(5) $(\omega=0.8)$ followed by the network as ASM local solvers.}
	\vspace{-0.7em}
	\begin{tabular}{c|ccccc}
		\hline
		& None & ASM(LU) & ASM(UNet) & ASM(FNO) & ASM(DeepONet) \\ \hline
		1 Level & 366 & 28 & 32 & 35 & 36 \\
		2 Level & -   & 14 & 14 & 15 & 19 \\ \hline
	\end{tabular}
	\label{tab:iterations_gaussian_bc}
	\vspace{-1.0em}
\end{table}

The number of FGMRES iterations are reported in Table \ref{tab:iterations_gaussian_bc}. Despite the simultaneous introduction of unseen boundary conditions and previously unseen solution features, all three networks successfully serve as subdomain solvers and yield convergent FGMRES iterations. These results indicate that the learned models are not merely fitting the sine- and cosine-based training examples but are instead approximating the underlying local solution operator. As a consequence, the trained networks remain effective when applied to problems containing substantially different solution patterns and boundary conditions.

\subsection{Generalization to different partition}

The structured partition employed during training was introduced solely to facilitate efficient batch processing and is not representative of the domain decomposition commonly encountered in practical additive Schwarz computations. It is therefore important to assess whether the trained networks remain effective when applied to more realistic partitioning strategies. In practice, subdomains often have different sizes due to the geometry of the computational domain, the treatment of boundary nodes, and the partitioning algorithm used. As a result, both number of degrees of freedom and the shape of the subdomains may vary significantly.

\begin{figure}
	\includegraphics[width=\linewidth]{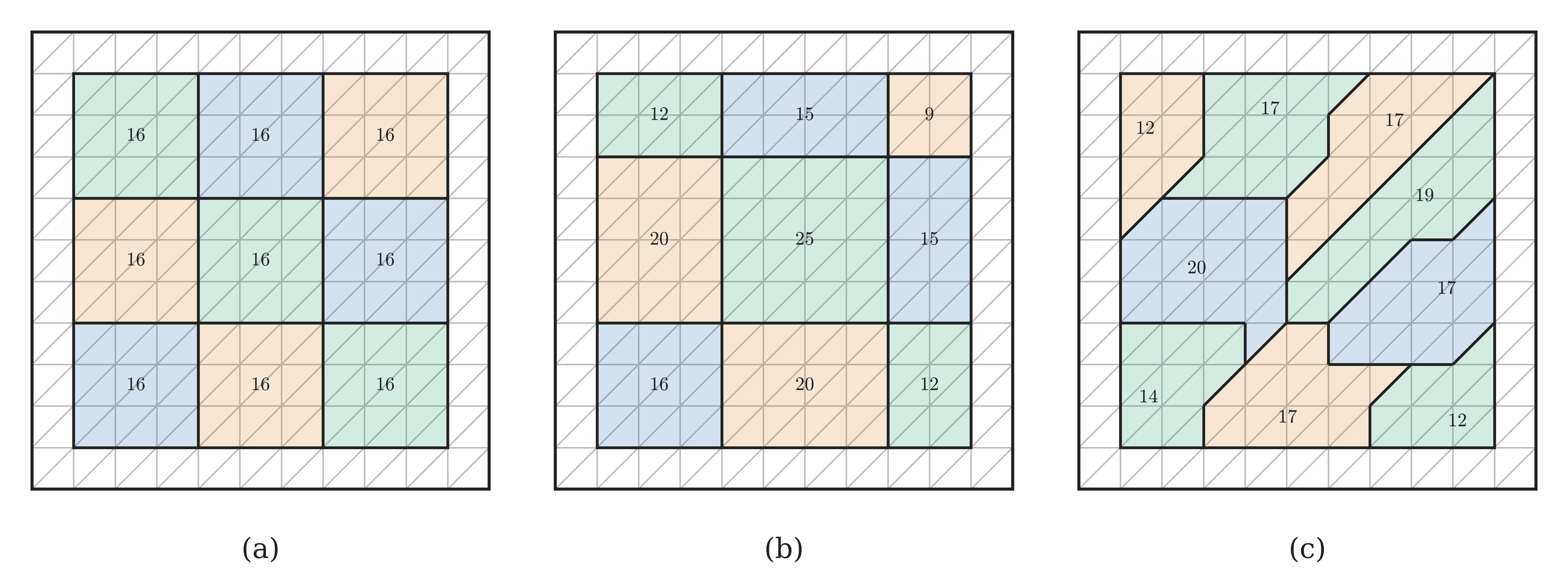}
	\vspace{-2.3em}
	\caption{Three example partitions of uniform triangulation of a square domain. The number in each subdomain shows the number of free points (excluding the boundary points) in each subdomain. The left panel illustrates the uniform partition used for training data generation, in which all subdomains have identical sizes, in the sense that all subdomains have the same number of degrees of freedom that do not belong to the Dirichlet boundary. The middle panel shows a simple partition based on the number of square elements,  that is, a partition typically used in a standard simulation. The right panel shows a partition obtained from METIS.}
	\label{fig:partitions}
	\vspace{-2.2em}
\end{figure}

Fig. \ref{fig:partitions} illustrates the three partitioning strategies considered in this study. The left panel shows the structured partition used during training, where all subdomains contain the same number of degree of freedom. This partition is generated by first specifying the local subdomain size and then constructing the global mesh accordingly. While this approach is convenient for training, it does not allow precise control of the global mesh size and produces highly uniform subdomains. The middle panel shows a more conventional structured partition, which is defined directly on the global mesh and includes boundary nodes in the partitioning process. Consequently, the subdomain near the boundary may differ in size from those in the interior. Furthermore, this partition is defined at the element level rather than through mesh-point construction, making it more representative of standard finite-element applications. Finally, the right panel shows a partition generated by METIS, which produces irregular subdomains shapes and varying numbers of local degree of freedom, closely resembling practical large-scale simulations.

In the next experiment, we fix the mesh size to $h=1/122$ and set $n_{sub}=5$. The computational domain is partitioned into $5\times5$ subdomains using the practical partitioning strategy shown in Fig. \ref{fig:partitions}(b). Unlike the structured partition used during training, the partitioning approach produces subdomains of different sizes, since the boundary subdomains contain fewer degrees of freedom than the interior ones. Table \ref{tab:change_overlap} reports the number of FGMRES iterations obtained for different overlap sizes. For the one-level ASM preconditioner, the iteration count decreases monotonically as the overlap size increases for all neural-network-based subdomain solvers. This behavior is consistent with the classical theory of overlapping domain decomposition methods, where a larger overlap generally leads to a more effective preconditioner. Moreover, the differences among the three network architectures are relatively small, indicating that all learned subdomain solvers benefit similarly from the increased overlap. For the two-level ASM preconditioner, once the coarse correction is incorporated, the number of FGMRES iterations becomes much less sensitive to the overlap size, which is consistent with the behavior observed when exact LU subdomain solves are employed. These results suggest that the neural-network-based subdomain solvers preserve the expected overlap dependence of the ASM preconditioner and remain effective within the two-level framework.

\begin{table}[h]
	\vspace{-1em}
	\centering
	\caption{The number of FGMRES iterations (mean $\pm$ maximum deviation) evaluated on the training dataset ($1\le n_1,n_2\le 12$) and an enlarged validation dataset ($13\le n_1,n_2\le 15$) with Jacobi(5) $(\omega=0.8)$ followed by the network as the ASM local solver when using different overlap. Partition (b) in Fig. \ref{fig:partitions} is used that lead to different subdomain size as in the training data. The mesh size is $h=1/122$ and partitioned into $5\times5$ subdomains.}
	\vspace{-0.7em}
	\resizebox{\textwidth}{!}{
		\begin{tabular}{c|r|lllll}
			\hline
			\multirow{2}{*}{}        & \multirow{2}{*}{\begin{tabular}[c]{@{}c@{}}Subdomain \\ solver\end{tabular}} & \multicolumn{5}{c}{Overlap} \\ \cline{3-7} 
			&                      & 0 & 1 & 2 & 3 & 4 \\ \hline
			\multirow{4}{*}{1 Level} & LU                   & $35.7\pm13.7$ & $27.0\pm10.0$ & $23.0\pm7.0$ & $20.4\pm5.4$ & $18.7\pm5.7$ \\
			& U-Net                & $49.4\pm13.6$ & $38.9\pm9.1$  & $32.9\pm8.1$ & $32.2\pm6.8$ & $28.3\pm5.7$ \\
			& FNO                  & $48.9\pm12.9$ & $37.4\pm9.6$  & $33.1\pm8.9$ & $30.7\pm8.3$ & $30.2\pm7.8$ \\
			& DeepONet             & $47.7\pm14.7$ & $37.5\pm9.5$  & $33.3\pm6.7$ & $31.5\pm6.5$ & $30.0\pm5.0$ \\ \hline
			\multirow{4}{*}{2 Level} & LU                   & $16.9\pm1.1$  & $15.1\pm1.1$  & $14.6\pm1.4$ & $14.8\pm1.2$ & $14.9\pm2.1$ \\
			& U-Net                & $18.2\pm1.2$  & $16.0\pm1.0$  & $15.3\pm1.7$ & $16.3\pm1.7$ & $16.0\pm2.0$ \\
			& FNO                  & $18.0\pm1.0$  & $16.0\pm1.0$  & $16.1\pm1.1$ & $16.3\pm1.3$ & $16.8\pm1.2$ \\
			& DeepONet             & $18.3\pm0.7$  & $18.2\pm1.8$  & $20.0\pm2.0$ & $21.4\pm1.6$ & $22.3\pm1.7$ \\ \hline
	\end{tabular}}
	\label{tab:change_overlap}
	\vspace{-1.3em}
\end{table}

Table \ref{tab:iterations_nsub} reports the number of FGMRES iteration counts for different numbers of subdomains with $h=1/512$. As $n_{sub}$ increases, the local subdomain problems become smaller and therefore closer in size to those used during training. For exact LU subdomain solves, the iteration count of the one-level ASM preconditioner increases with $n_{sub}$, while the two-level method exhibits only a mild increase, consistent with the classical behavior and theory of the additive Schwarz methods. U-Net closely reproduce this trend for both one-level and two-level preconditioners. In contrast, FNO and DeepONet exhibit decreasing iteration counts as $n_{sub}$ increases. Since larger values of $n_{sub}$ correspond to smaller local problems that are more similar to the training data, this behavior suggests that the approximation quality of FNO and DeepONet deteriorates as the subdomain size moves away from the training regime. These results highlight the importance of subdomain-size generalization when neural networks are used as local solvers.

\begin{table}[h]
	\centering
	\vspace{-1em}
	\caption{The number of FGMRES iterations (mean $\pm$ maximum deviation) evaluated on the training dataset ($1\le n_1,n_2\le 12$) and an enlarged validation dataset ($13\le n_1,n_2\le 15$) with Jacobi(5) $(\omega=0.8)$ followed by the network as the ASM local solver for increasing the number of subdomains $n_{sub}$. The global mesh is $h=1/512$. The overlap $\delta$ is fixed to 2.}
	\label{tab:iterations_nsub}
	{%
		\begin{tabular}{c|r|lll}
			\hline
			\multirow{2}{*}{}        & \multirow{2}{*}{\begin{tabular}[c]{@{}l@{}}Subdomain\\ solver\end{tabular}} & \multicolumn{3}{c}{$n_{sub}$} \\ \cline{3-5} 
			&          & 5 & 10 & 15 \\ \hline
			\multirow{4}{*}{1 Level} & LU       & $37.9\pm18.9$ & $38.7\pm32.3$ & $42.0\pm40.0$ \\
			& U-Net    & $86.1\pm23.9$ & $96.4\pm28.6$ & $105.3\pm36.7$ \\
			& FNO      & $173.5\pm60.5$ & $131.6\pm41.4$ & $112.5\pm42.5$ \\
			& DeepONet & $117.6\pm21.4$ & $87.0\pm32.0$ & $87.3\pm38.7$ \\ \hline
			\multirow{4}{*}{2 Level} & LU       & $15.8\pm1.2$ & $16.5\pm0.5$ & $16.8\pm0.8$ \\
			& U-Net    & $16.1\pm0.9$ & $17.8\pm0.8$ & $17.0\pm0.0$ \\
			& FNO      & $29.8\pm1.2$ & $23.4\pm0.6$ & $19.8\pm0.8$ \\
			& DeepONet & $48.1\pm1.9$ & $35.1\pm1.1$ & $27.2\pm1.2$ \\ \hline
		\end{tabular}%
	}\vspace{-1.2em}
\end{table}

\begin{figure}[h]
	\vspace{-1em}
	\includegraphics[width=\linewidth]{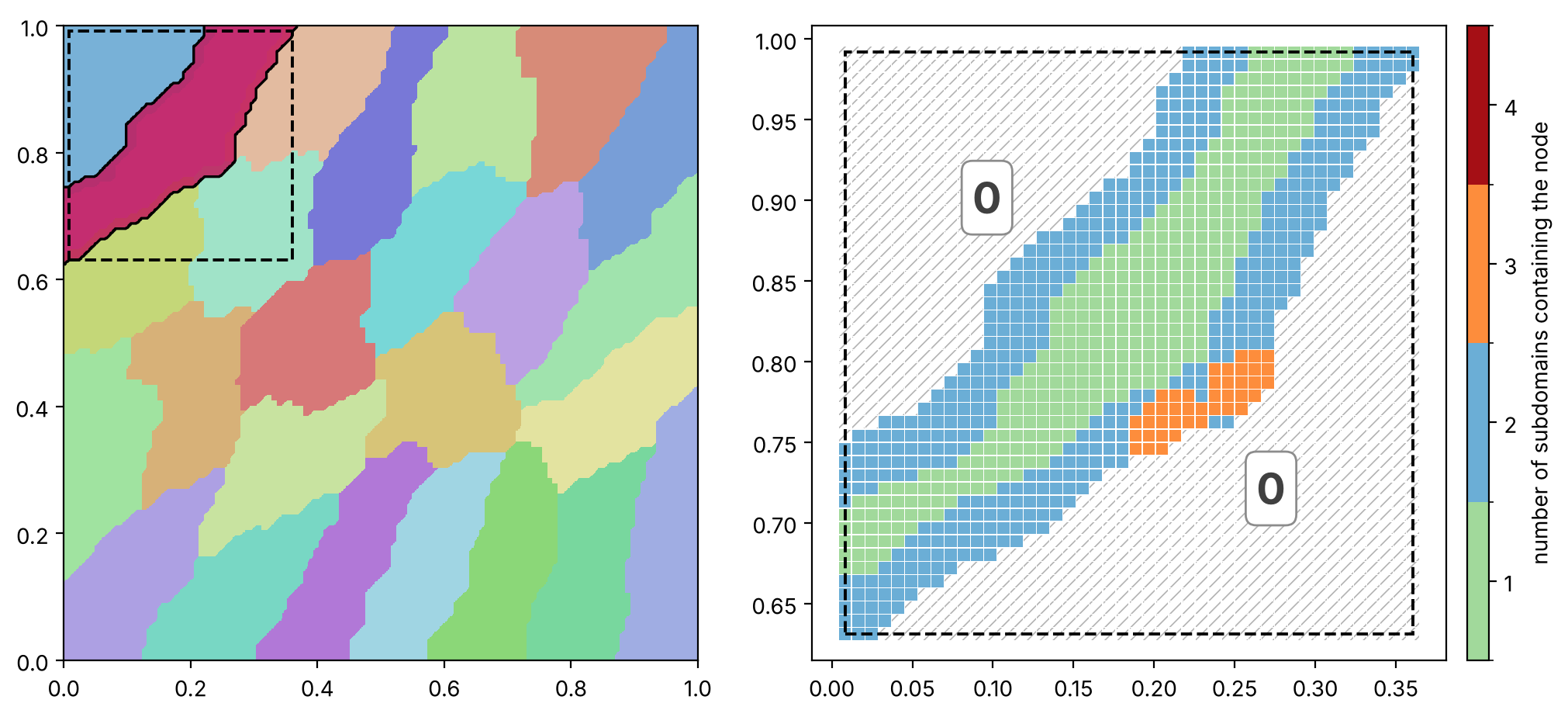}
	\vspace{-2.2em}
	\caption{An example for the embedding process when applying the surrogate solvers to irregular subdomains. The subdomain is first embedded into a square mesh and the values at the points not in the subdomain (with overlap) is set to be 0. The values in the subdomain are kept.}
	\label{fig:partition_input_network}
	\vspace{-0.7em}
\end{figure}

Graph-partitioning tools such as METIS are widely used in large-scale simulations because they can generate high-quality decompositions for complex geometries. In contrast to the structured partitions considered previously, the resulting subdomains are typically irregular in shape and contain different number of degrees of freedom. Since the networks are trained using structured subdomains, an additional preprocessing step is required before they can be applied to such irregular partitions. To achieve this, each irregular subdomain is embedded into its bounding box, as illustrated in Fig. \ref{fig:partition_input_network}. A structured grid is then constructed on the bounding box. Degrees of freedom belonging to the original subdomain retain their values, while points outside the subdomain are assigned zero values. The neural network prediction is performed on the resulting structured representation, and only the values corresponding to the original subdomains are retained after inference. This embedding procedure enables the trained networks to be applied to irregular subdomains without modifying the network architecture or retraining the models.

Table \ref{tab:change_partition} reports the number of FGMRES iterations obtained using different partitioning strategies. The results show that the trained networks remain effective even when applied to irregular METIS partitions, demonstrating that the proposed subdomain solvers are not restricted to the structured decompositions used during training. This robustness is particularly important for practical large-scale applications, where irregular domain partitions are commonly employed to improve load balancing and accommodate complex geometries.
\begin{table}[h]
	\centering
	\caption{The number of FGMRES iterations (mean $\pm$ maximum deviation) evaluated on the training dataset ($1\le n_1,n_2\le 12$) and an enlarged validation dataset ($13\le n_1,n_2\le 15$). Method 1 is the partition strategy used to generate the training data, with equally sized subdomains. Method 2 is a simple element-based geometric partition strategy for square domains, producing subdomains of different sizes. Method 3 is the graph-based partition method. The mesh size is $h=1/122$ and partitioned into 25 subdomains. The overlap $\delta=2$.}
	\vspace{-1.0em}
	\begin{tabular}{c|r|lll}
		\hline
		\multirow{2}{*}{}        & \multirow{2}{*}{\begin{tabular}[c]{@{}l@{}}Subdomain \\ solver\end{tabular}} & \multicolumn{3}{c}{Partition method} \\ \cline{3-5} 
		&          & \multicolumn{1}{c}{1} & \multicolumn{1}{c}{2} & \multicolumn{1}{c}{3} \\ \hline
		\multirow{4}{*}{1 Level} & LU       & $19.5\pm4.5$ & $23.0\pm7.0$ & $39.6\pm7.6$ \\
		& U-Net    & $28.1\pm6.9$ & $32.9\pm8.1$ & $43.3\pm8.3$ \\
		& FNO      & $30.0\pm8.0$ & $33.1\pm8.9$ & $47.2\pm8.8$ \\
		& DeepONet & $30.7\pm7.3$ & $33.3\pm6.7$ & $48.8\pm7.2$ \\ \hline
		\multirow{4}{*}{2 Level} & LU       & $15.0\pm1.0$ & $14.6\pm1.4$ & $16.1\pm1.1$ \\
		& U-Net    & $15.2\pm1.2$ & $15.3\pm1.7$ & $18.8\pm1.2$ \\
		& FNO      & $15.5\pm1.5$ & $16.1\pm1.1$ & $21.7\pm1.3$ \\
		& DeepONet & $20.4\pm1.6$ & $20.0\pm2.0$ & $32.9\pm2.1$ \\ \hline
	\end{tabular}
	\label{tab:change_partition}
	\vspace{-1.2em}
\end{table}

The results show that the partitioning strategy has a noticeable impact on convergence. For the one-level ASM preconditioner, the number of FGMRES iterations increases when moving from the uniform training partition to partitions with nonuniform or irregular subdomains. The increase is most significant for the METIS partition, indicating that irregular subdomain geometries present a more challenging setting for the learned local solvers. A similar trend is observed for the two-level ASM preconditioner. Nevertheless, all network-based preconditioners remain effective and preserve convergence under the alternative partitioning strategies.

\section{Conclusions}
\label{sec:conclusions}
In this paper, we proposed a neural-operator-based subdomain solver for additive Schwarz preconditioners and demonstrate its effectiveness on Poisson's equation. By embedding neural networks within a classical iterative framework, the proposed approach combines the reliability of traditional numerical methods with the computational advantages of modern machine learning models. A key finding of this work is that the learned subdomain solvers generalize remarkable well across unseen meshes, subdomain configurations, overlap parameters, and discretization settings, eliminating the need to rebuild local solvers when these problem characteristics change. This transferability, together with the accelerator-friendly nature of neural-operator architectures, suggests a new direction for constructing reusable components in domain decomposition methods.

\section*{Author contributions \& AI usage}Yujie Gong: Conceptualization, Methodology, Software, Writing - original draft \& editing. Axel Klawonn: Conceptualization, Methodology, Writing - review \& editing. Martin Lanser: Conceptualization, Methodology, Writing - review \& editing. Janine Weber-Hamacher: Conceptualization, Methodology, Writing - review \& editing. AI models were used to assist with improving the clarity of the text, as well as assist with development of some of the test cases in the generalization of the trained networks.
\section*{Acknowledgments}
We gratefully acknowledge the use of the computational facilities of the Center for Data and Simulation Science (CDS) at the University of Cologne.

\bibliographystyle{siamplain}
\bibliography{nn_subdomain_simple}
\end{document}

%% file: ex_shared.tex
\usepackage{lipsum}
\usepackage{ulem}
\usepackage{amsfonts}
\usepackage{graphicx}
\usepackage{epstopdf}
\usepackage{algorithmic}
\usepackage{tabularx}
\usepackage{booktabs}
\usepackage{array}
\usepackage{multirow}

\ifpdf
  \DeclareGraphicsExtensions{.eps,.pdf,.png,.jpg}
\else
  \DeclareGraphicsExtensions{.eps}
\fi

\newsiamremark{remark}{Remark}
\newsiamremark{hypothesis}{Hypothesis}
\crefname{hypothesis}{Hypothesis}{Hypotheses}
\newsiamthm{claim}{Claim}
\newsiamremark{fact}{Fact}
\crefname{fact}{Fact}{Facts}

\headers{Neural Subdomain Solvers for Schwarz Methods}{Y. Gong, A. Klawonn, M. Lanser, and J. Weber-Hamacher}

\title{Neural Subdomain Solvers for Schwarz Methods:\\ A Study of Generalization and  Convergence
}

\author{Yujie Gong\footnotemark[2]\ \footnotemark[3] \and Axel Klawonn\footnotemark[2]\ \footnotemark[3] \and Martin Lanser\footnotemark[2]\ \footnotemark[3] \and Janine Weber-Hamacher\footnotemark[2]\ \footnotemark[3]}

\usepackage{amsopn}

\usepackage{multirow}
\usepackage{tikz}
\usetikzlibrary{arrows.meta, positioning}
